\documentclass[11pt,a4paper]{article}
\usepackage{authblk}
\usepackage[T1]{fontenc}
\usepackage[utf8]{inputenc}
\usepackage{lmodern}
\usepackage{amsmath,amssymb,amsthm,mathtools}
\usepackage[margin=27mm]{geometry}
\usepackage{microtype,xcolor,xurl,booktabs,array,enumitem,tikz}
\usepackage{placeins}
\usepackage[colorlinks=true,linkcolor=blue,citecolor=blue,urlcolor=blue]{hyperref}

\newtheorem{theorem}{Theorem}[section]
\newtheorem{proposition}[theorem]{Proposition}
\newtheorem{lemma}[theorem]{Lemma}
\theoremstyle{definition}
\newtheorem{remark}[theorem]{Remark}
\theoremstyle{plain}
\newtheorem*{theoremA}{Theorem A}
\newtheorem*{corB}{Corollary B}

\newcommand{\CC}{\mathbb C}
\newcommand{\QQ}{\mathbb Q}
\newcommand{\NN}{\mathbb N}
\newcommand{\TT}{\mathbb T}
\newcommand{\DD}{\mathbb D}
\newcommand{\EE}{\mathbb E}
\newcommand{\PP}{\mathbb P}
\newcommand{\BB}{\mathcal B}
\newcommand{\OO}{\mathcal O}
\newcommand{\cC}{\mathcal C}
\newcommand{\ran}{\operatorname{ran}}
\newcommand{\spn}{\operatorname{span}}
\newcommand{\rank}{\operatorname{rank}}
\newcommand{\re}{\operatorname{Re}}
\newcommand{\norm}[1]{\lVert#1\rVert}
\newcommand{\ip}[2]{\langle#1,#2\rangle}
\newcommand{\abs}[1]{\lvert#1\rvert}
\newcommand{\one}[1]{\abs{#1}_1}
\newcommand{\dnorm}[1]{\norm{#1}_{\DD}}

\numberwithin{equation}{section}
\setlist[enumerate]{itemsep=2pt,topsep=4pt}
\setlist[itemize]{itemsep=2pt,topsep=4pt}

\title{A Hilbert space counterexample to the invariant subset problem}
\author[1]{Catalin Badea}
\author[2]{Francisco Calderaro}
\author[2]{Waleed Noor}
\author[3]{Lua Viana Reis}
\affil[1]{Department of Mathematics and Statistics, University of Reading,
United Kingdom, and UMR 8524 -- Laboratoire Paul Painlev\'e,
Universit\'e de Lille, France\\
\texttt{c.badea@reading.ac.uk} \quad \texttt{cbadea@univ-lille.fr}}
\affil[2]{IMECC, Universidade Estadual de Campinas, Campinas, SP,
Brazil\\
\texttt{francisco.calderaro027@gmail.com} \quad
\texttt{waleed@unicamp.br}}
\affil[3]{Mathematical Institute, University of Bonn, Germany\\
\texttt{viana@math.uni-bonn.de}}
\date{}
\begin{document}
\maketitle

\begin{abstract}
We construct a bounded linear operator \(T\) on (separable, infinite-dimensional, complex) Hilbert space such that every non-zero vector is hypercyclic for both \(T\) and \(T^*\). The norm of \(T\) can be chosen arbitrarily close to one. We also describe further properties of the iterates of \(T\) and \(T^*\), as well as the spectrum and essential spectrum of \(T\). The proof is based on a modification of the recent coupled-block construction yielding a counterexample to the invariant subspace problem.
\end{abstract}



\section{Introduction}

\subsection{Cyclic and hypercyclic vectors}

Let $T$ be a bounded operator on a separable infinite-dimensional
complex Hilbert space $H$. We write $\ell^2=\ell^2(\NN,\CC)$, where
$\NN=\{1,2,3,\ldots\}$, for the standard model of such a space. A
vector $x\in H$ is \emph{hypercyclic} for $T$ if its orbit
\[
 \OO_T(x)=\{T^nx:n=0,1,2,\ldots\}
\]
is dense in $H$, and it is \emph{cyclic} for $T$ if the linear span of
$\OO_T(x)$ is dense in $H$. The operator $T$ is \emph{hypercyclic}
(respectively \emph{cyclic}) if it has a hypercyclic (respectively
cyclic) vector.

The closed linear span of the orbit of $x$ is the
smallest closed invariant subspace containing $x$, and the closure of
the orbit is the smallest closed invariant \emph{set} containing $x$;
here a set $F$ is invariant if $T(F)\subseteq F$. Hence every non-zero
vector is cyclic exactly when the only closed invariant subspaces are
$\{0\}$ and $H$, and every non-zero vector is hypercyclic exactly when
the only non-empty closed invariant sets are $\{0\}$ and $H$. We
call an operator with the second property \emph{universally
hypercyclic}.

The coupled-block construction of Claude (Anthropic)
gives a Hilbert space operator for which every non-zero vector is
cyclic~\cite{Hexagon}; the paper~\cite{BadeaHex} gives a detailed
exposition and shows that a minor modification of the construction produces a quasinilpotent example.
See also \cite{Badea} for a more elaborate construction of counterexamples to the invariant subspace problem.

The present paper is self-contained: no result from
\cite{Badea,BadeaHex,Hexagon} is used below. In particular,
Proposition~\ref{prop:universal-cyclicity} contains a complete proof
that every non-zero vector is cyclic for the operator constructed here,
so a distinct counterexample to the invariant subspace problem is presented along the way. On Banach spaces the invariant subspace problem was solved negatively
by Enflo~\cite{Enflo} and Read~\cite{Read84}; Read's examples include operators on
$\ell^1$ without non-trivial closed invariant subspaces~\cite{Read85}.

For a counterexample to the invariant \emph{subset} problem one asks for an
operator for which every non-zero vector is hypercyclic. Read
constructed such an operator on $\ell^1$~\cite{Read}. Its adjoint acts
on the non-separable space $\ell^\infty$, so it has no hypercyclic
vectors at all. On Hilbert space, several partial results are known.
For instance, Grivaux and Roginskaya constructed
an operator whose orbit closures are subspaces~\cite{GR08}, and two
operators whose joint semigroup orbit is dense at every non-zero
vector~\cite{GR13}. In another construction, given $0<\delta<1$, the
orbit of each vector outside an exceptional line comes within $\delta$
of a fixed hypercyclic unit vector~\cite[Theorem~1.7]{GR14}.

The existence of a hypercyclic operator whose adjoint is also
hypercyclic is itself a non-trivial fact: Herrero asked whether such an
operator exists on Hilbert space~\cite[Question~2]{Herrero}, and
Salas~\cite{Salas} gave a positive answer. For the operator $T$ constructed below, \emph{every} non-zero vector is hypercyclic
for $T$ and for $T^*$.

The aim of this paper is to prove the following result. We denote by
\[
 \mathcal A(T)=\overline{\{p(T):p\in\CC[z]\}}^{\|\cdot\|}
\]
the norm-closed unital algebra generated by $T$, by $\sigma(T)$ the
spectrum of $T$, and by $r(T)$ its
spectral radius.

\begin{theoremA}
For every $\varepsilon>0$ there exists a bounded linear operator $T$ on
$\ell^2$ with $\norm T<1+\varepsilon$ such that every non-zero vector
is hypercyclic for both $T$ and $T^*$. Its spectrum and its Fredholm
essential spectrum are the closed unit disc. For every $A\in\mathcal A(T)$ there
is a strictly increasing sequence of positive integers $(k_j)$ such that
\[
 T^{k_j}\longrightarrow A\quad\text{in the strong-$*$ topology},
 \qquad \norm{T^{k_j}}\longrightarrow\max\{1,\norm A\}.
\]
\end{theoremA}

The quantity $\max\{1,\|A\|\}$ in Theorem~A is the least possible limiting
norm. Indeed, for every hypercyclic operator $S$, if $S^{k_j}\to A$ strongly
along a strictly increasing sequence of positive integers, then
\[
  \liminf_{j\to\infty}\|S^{k_j}\|\ge\max\{1,\|A\|\}.
\]
To see this, note that if $r(S)<1$, then $\|S^k\|\to0$ by the spectral radius
formula, and every orbit of $S$ tends to $0$. Hence $r(S)\ge1$, and so
$\|S^k\|\ge r(S^k)=r(S)^k\ge1$ for every $k$; moreover
$\liminf_j\|S^{k_j}\|\ge\|A\|$ because $S^{k_j}\to A$ strongly. The operator
$T$ of Theorem~A attains this bound for every $A\in\mathcal A(T)$. The condition on the norm of $T$ is also optimal: an
operator $T$ with $\norm T\le1$ cannot be hypercyclic, since all of
its orbits are bounded.

Theorem~A is consistent with, and complementary to, two positive
results on invariant subspaces. Brown, Chevreau and
Pearcy~\cite{BCP} proved that every contraction on Hilbert space whose
spectrum contains the unit circle has a non-trivial closed invariant
subspace, and Ambrozie and M\"uller~\cite{AM} extended this to
polynomially bounded operators. The spectrum of the operator $T$ of
Theorem~A is the closed unit disc, which contains the unit circle, and
$T$ has no non-trivial closed invariant subspace; hence $T$ can be
neither a contraction nor polynomially bounded.
%% V13[2]
Explicit monomials $z^k$ for which $\norm{T^k}$ is arbitrarily large
are given at the end of Subsection~\ref{subsec:conv-levels}.
As a consequence of Theorem A, we immediately obtain the following.

\begin{corB}
For every $\varepsilon>0$ there exists a bounded linear operator $T$
on $\ell^2$ with $\norm T<1+\varepsilon$ whose only closed non-empty invariant
subsets are $\{0\}$ and $\ell^2$. The same holds for
$T^*$.
\end{corB}

\begin{proof}
Let $T$ be as in Theorem~A, and let $F$ be a closed non-empty invariant set of
$T$ other than $\{0\}$. If $x\in F\setminus\{0\}$,
then $F$ contains $\OO_T(x)$ and hence its closure, which is $\ell^2$
by Theorem~A. The same argument applies to $T^*$.
\end{proof}

\begin{table}[htbp]
\centering
\small
\begin{tabular}{@{}>{\raggedright\arraybackslash}p{0.29\textwidth}>{\raggedright\arraybackslash}p{0.66\textwidth}@{}}
\toprule
Symbol & Meaning\\
\midrule
$\OO_T(x)$, $\mathcal A(T)$ & orbit of $x$, and norm-closed unital algebra generated by $T$\\
$\sigma(T)$, $\sigma_{\mathrm{ap}}(T)$, $\sigma_{\mathrm{ess}}(T)$, $r(T)$ & spectrum, approximate point spectrum, Fredholm essential spectrum, and spectral radius\\
$\one p$, $\dnorm p$ & sum of the moduli of the coefficients of $p$, and maximum of $\abs p$ on $\overline\DD$\\
$(K,t,e)$, $d$, $\xi_i$, $\kappa$, $\kappa'$ & a block, its dimension, the coordinate functionals of its cyclic basis, and its two basis constants\\
$\phi_{r,i}$, $h_{r,i}$ & orthonormal coordinates and chain basis of a grid\\
$r_*$, $c$ ($P$ in Section~\ref{sec:separation}) & number of rows and row length\\
$J_r$, $J_-,J_+$, $J$ & copy-head isometries in a grid, a separation step, and a conversion step\\
$\gamma_r$, $\Gamma_r$, $\rho$ & gap scale, recursion-head scale, and gap growth factor\\
$\ell$, $a_r$ & degree bound, and polynomial of a recursion head\\
$S$, $D$, $\beta$, $B$ & grid operator, comparison operator, boundary sum, and the bound $\max\{1+\tau,\max_{k<d}\norm{t^k}\}$\\
$\lambda$, $P_0$, $\varpi$ & separation factor in the targets $-\lambda t$ and $+\lambda t$, minimal row length, and splitting error\\
$m$, $w_r$, $G_r$, $\vartheta$, $d'$ & number of conversion rows after the first, their weights, head scales, head-scale ratio, and $d+\ell$\\
$F$, $\Upsilon_r$, $L$, $b$, $C_b$, $K_1$ & truncated shift on $\CC^{d'}$, the map $e'_i\mapsto h_{r,i}$, the operator $q(F)\Pi_d$, a number in $(\abs{q(0)},\vartheta)$, a constant with $\norm{L^k}\le C_bb^k$, and the bound for $\norm{\Upsilon_r}/G_r$\\
$(K_n,T_n,e_n)$, $d_n$ & tower block and its dimension at level $n$\\
$V_n$, $W_n^\pm$, $D_{n+1}$ & embedding into $K_{n+1}$, maps back to $K_n$, and comparison on $K_{n+1}$\\
$\tau_n$, $\eta_j$, $\tilde\eta_n$ & parameter in $\rho_n^{d_n}=1+\tau_n$, perturbation tolerance at level $j\ge1$, and tail $\sum_{j>n}\eta_j$\\
$\mathcal T_n$, $\theta_n$, $\nu_{n+1}$ & polynomial tests, bound on their coefficient norms, and error in passing tests to the next level\\
$\mu_{n+1}$, $\bar\mu_n$ & reach bound at $n\equiv0\pmod3$, and minimum of $1$ and the earlier recorded bounds\\
$W_\omega$, $\cC_n$ & pull-back $K_N\to K_{n_1}$ along a sequence of signs $\omega$, and the averaging map $(A_+,A_-)\mapsto\frac12\sum_\pm(W_n^\pm)^*A_\pm W_n^\pm$\\
$q_n$, $c_n$, $E_n$ & target, row length, and error $T^{c_n}-q_n(T)$ at conversion level $n$\\
$\iota_n$, $P_n$ & embedding into $H=\ell^2$ and projection onto $\iota_nK_n$\\
\bottomrule
\end{tabular}
\caption{Main symbols of the construction.}
\label{tab:notation}
\end{table}

\subsection{The construction, using two finite-dimensional steps}

The constructed operator is a limit of nilpotent matrices $T_n$ acting on
finite-dimensional Hilbert spaces $K_n$, with isometric embeddings
$V_n: K_n \hookrightarrow K_{n+1}$. Each $T_n$ has a single Jordan block, and
$T_{n+1}$ almost agrees with $T_n$ on the embedded copy of $K_n$. We identify the spaces $K_n$ with nested subspaces of
$H=\ell^2$ by isometries $\iota_n$ satisfying
$\iota_{n+1}V_n=\iota_n$, with $\bigcup_n\iota_n K_n$ dense in $H$.

Each cycle consists of two separation steps and one conversion step.
The first separation gives a positive lower bound on a matrix
coefficient of a polynomial test. Once this bound is known, the second
separation makes the test coefficients small enough that the next
conversion costs only a fraction of each recorded lower bound. It also
increases the dimension beyond the degree of the next polynomial target.

\emph{Separation.} To prove that $x\ne0$ is cyclic, one has to show that no vector $y\neq 0$ is orthogonal to $p(T)x$ for every polynomial $p$. A separation step places
two copies of $K_n$ in different places in a long Jordan chain, in
such a way that a high power of $T_{n+1}$ acts approximately as
$-\lambda T_n$ on the first copy and as $+\lambda T_n$ on the second.
Polynomials in $T_{n+1}$ can then act differently on the two copies.
The old space is diagonally embedded in the two copies, and an average
over the two projections back onto it controls $x$ and $y$ at the same
time. This is the mechanism behind the \emph{coupled-block
construction} found in the counterexample to the invariant subspace problem~\cite{Hexagon,BadeaHex}; it yields a lower bound for a
matrix coefficient $\re\ip{p(T)x}{y}$ which survives the passage to the
limit (Proposition~\ref{prop:universal-cyclicity}). The grid of a
separation step is shown in Figure~\ref{fig:separation}.

\emph{Conversion.} Arrange a long Jordan chain in rows of length $c$.
One application of the new matrix $S$ moves one place along the chain,
and $S^c$ moves down one whole row. The first row begins with a copy of
$K_n$, the \emph{head} of the row. The remaining chain vectors form the
\emph{gap} and are orthogonal to the copy of $K_n$. The first few gap
vectors have very small norm, and their norms grow geometrically along
the row. The head of
the second row is chosen so that $S^c$ acts on the copy of $K_n$ as a
prescribed polynomial $q(T_n)$, up to a small error. For instance, if
$K_n$ has an orthonormal basis $u_0,u_1$ with $T_nu_0=u_1$, $T_nu_1=0$,
and $q(z)=a+bz$, one arranges
\[
 S^cu_0=au_0+bu_1+\Gamma f_0,\qquad S^cu_1=au_1+bg+\Gamma f_1,
\]
where $f_0,f_1$ are orthonormal vectors in the second row, $\Gamma$ is
small, and $g$, the next vector of the chain after $u_1$, is a vector of
small norm in the gap of the first row. The vectors $g$, $f_0$ and $f_1$
are orthogonal to $K_n$, so the compression of $S^c$ to $K_n$ (see Subsection~\ref{subsec:conventions}) is
exactly $q(T_n)$. The further rows control
$\norm{S^c}$ on the whole new space. To see why this is needed,
let $A$ be the target operator on $H$. If $P_n$
is the orthogonal projection of $H$ onto $\iota_nK_n$ and
$\sup_j\norm{T^{c_j}}\le C$, then for every fixed $n$
\[
 \norm{(T^{c_j}-A)x}\le(C+\norm A)\,\norm{x-P_nx}+\norm{(T^{c_j}-A)P_nx}.
\]
Letting first $j\to\infty$ and then $n\to\infty$, this extends the
convergence $T^{c_j}\to A$ from $\bigcup_n\iota_nK_n$ to every vector
of $H$. The same estimate applies to the adjoints.

In the recursion which defines the further rows, we multiply the
coefficients of $q$ by weights which decrease linearly from $1$ in the
first row to $0$ in the last (Proposition~\ref{prop:conversion} and
Figure~\ref{fig:conversion}). The target can then be any polynomial
$q$, and the adjoint $(S^*)^c$ is controlled as well. By
Proposition~\ref{prop:sharp}, $\norm{S^c}$ can be made arbitrarily
close to $\max\{1,\norm{q(T_n)}\}$, the lower bound imposed by the gaps
and the compression.

Once every $q(T)$ is a strong limit of powers of $T$, the orbit closure
of $x$ contains all vectors $q(T)x$. These are dense whenever $x$ is cyclic.
The adjoint estimates give the corresponding inclusion for $T^*$ along
the same powers. The sharp finite-block bound of
Proposition~\ref{prop:sharp} will also give the limiting norm in
Theorem~A.

\subsection{Organisation and conventions} \label{subsec:conventions}

Section~\ref{sec:rows} sets up the row grids and proves the identities
on which all later estimates rest. Sections~\ref{sec:separation}
and~\ref{sec:conversion} contain the separation and the conversion
step. Section~\ref{sec:tower} builds the tower, determines the spectrum
of its limit operator and proves Theorem~A. Table~\ref{tab:notation} lists the main symbols of the
construction.
%% REV[04]
The order in which the parameters of one cycle of the construction are
chosen, and what each of them depends on, is summarised in
Table~\ref{tab:order} of Subsection~\ref{sec:schedule}.

\emph{Conventions.} Inner products are linear in the first variable.
$\BB(H)$ is the algebra of bounded operators on $H$.
Strong convergence $A_j\to A$ means
$A_jx\to Ax$ for every $x$. Strong-$*$ convergence means that both
$A_j\to A$ and $A_j^*\to A^*$ strongly.
We use the conventions $\deg 0=-\infty$ and $0^0=1$. We write
$\DD=\{z\in\CC:\abs z<1\}$ and $\TT=\partial\DD$. Besides the spectrum
$\sigma(T)$ and the spectral radius $r(T)$, we use the approximate
point spectrum $\sigma_{\mathrm{ap}}(T)$ and the Fredholm essential
spectrum $\sigma_{\mathrm{ess}}(T)$, the set of $\lambda\in\CC$ for
which $T-\lambda I$ is not Fredholm. For a polynomial
$p(z)=\sum_jp_jz^j$ we put
\[
 \one p=\sum_j\abs{p_j},\qquad\dnorm p=\max_{\abs z\le1}\abs{p(z)} ;
\]
thus $\dnorm p\le\one p$ and $\one{pq}\le\one p\one q$. For a closed
subspace $K$ of $H$ with orthogonal projection $P_K$, the
\emph{compression} of $T\in\BB(H)$ to $K$ is $P_KT|_K\in\BB(K)$.
For $w>0$, the \emph{truncated shift of weight $w$} on a space with orthonormal basis $f_0,\ldots,f_{k-1}$ sends $f_i$ to
$wf_{i+1}$ for $i<k-1$ and $f_{k-1}$ to $0$; its $j$th power has norm
$w^j$ for $j<k$ and vanishes for $j\ge k$.

%% REV[05]

\FloatBarrier

\section{Row grids}\label{sec:rows}

All finite-dimensional constructions of this paper are instances of
one scheme: a long Jordan chain, arranged in rows, whose vectors are
prescribed in a fixed orthonormal basis.

\subsection{Blocks}

A \emph{block} is a triple $(K,t,e)$, where $K$ is a complex Hilbert
space of finite dimension $d\ge1$, $t$ is a nilpotent operator on $K$,
and $e\in K$ is a cyclic vector for $t$; thus $e,te,\ldots,t^{d-1}e$ is
a basis of $K$ and $t^d=0$. Let $\xi_0,\ldots,\xi_{d-1}$ be the
coordinate functionals of this basis, so that $v=\sum_{i<d}\xi_i(v)\,t^ie$,
and put
\[
 \kappa=\sum_{i<d}\norm{\xi_i},\qquad \kappa'=\sum_{i<d}\norm{t^ie}.
\]
An estimate on the cyclic basis gives an operator estimate: if a
linear map $A$ from $K$ into a normed space satisfies
$\norm{At^ie}\le C$ for all $i<d$, then $\norm A\le\kappa C$, since
$Av=\sum_{i<d}\xi_i(v)\,At^ie$. We call $\kappa$ and $\kappa'$ the \emph{constants
of the block}.

\subsection{Grids and the chain basis}\label{subsec:grid}

Fix a block $(K,t,e)$ of dimension $d$, integers $r_*\ge1$ (the number of
rows), $\ell\ge1$ and $c\ge d+\ell+1$ (the length of the rows), and a number
$\rho>1$. Let $E$ be a Hilbert space with orthonormal basis
\[
 \phi_{r,i}\qquad(0\le r<r_*,\ 0\le i<c).
\]
We call $\phi_{r,0},\ldots,\phi_{r,c-1}$ the \emph{coordinates of
row}~$r$. Each row $r$ is divided into a \emph{head}, consisting of its
first $n_r$ coordinates, where $1\le n_r\le d$, and a \emph{gap},
consisting of the others. Each gap is non-empty since $c>d\ge n_r$.
Each row has a \emph{gap scale}
$\gamma_r>0$; we put
\[
 g_{r,i}=\gamma_r\rho^i\phi_{r,i}\qquad(0\le i<c).
\]
We now define vectors $h_{r,i}$, row by row. In the gaps,
$h_{r,i}=g_{r,i}$ for $n_r\le i<c$. Each head is of one of two kinds.
\begin{itemize}
\item A \emph{copy head} has length $n_r=d$. It comes with an isometry
 $J_r$ of $K$ onto the span of the head coordinates and a scale
 $s_r>0$, and
 \[
  h_{r,i}=s_rJ_rt^ie\qquad(0\le i<d).
 \]
 Row $0$ always has a copy head.
\item A \emph{recursion head} belongs to a row $r\ge1$. It comes with
 a polynomial $a_r(z)=\sum_{j=0}^{\ell}a_{r,j}z^j$ of degree at most $\ell$
 and a \emph{head scale} $\Gamma_r>0$, and
 \begin{equation}\label{eq:row-rec}
  h_{r,i}=\sum_{j=0}^{\ell}a_{r,j}\,h_{r-1,i+j}+\Gamma_r\phi_{r,i}
  \qquad(0\le i<n_r).
 \end{equation}
\end{itemize}
%% REV[06]
The indices in \eqref{eq:row-rec} satisfy $i+j\le d-1+\ell<c$, so the
right-hand side involves only vectors of row $r-1$, which are already
defined. The vectors $h_{r,i}$ form a basis of $E$, the \emph{chain
basis}. Indeed, write $E_r$ for the span of the coordinates of the rows
$0,\ldots,r$, with $E_{-1}=\{0\}$. In a gap, $h_{r,i}$ is a non-zero
multiple of $\phi_{r,i}$. On a recursion head,
$h_{r,i}-\Gamma_r\phi_{r,i}\in E_{r-1}$ with $\Gamma_r\ne0$. On a copy
head, the vectors $h_{r,0},\ldots,h_{r,d-1}$ are $s_r$ times the image
under the isometry $J_r$ of the basis $e,te,\ldots,t^{d-1}e$ of $K$,
hence a basis of the span of the head coordinates. Thus, modulo
$E_{r-1}$, the vectors $h_{r,0},\ldots,h_{r,c-1}$ are a basis of the
span of the coordinates of row $r$, and the claim follows by induction
on $r$. We put $h_{r_*,i}=0$.

Let $S$ be the operator on $E$ which advances the chain basis in
lexicographic order:
\[
 Sh_{r,i}=h_{r,i+1}\quad(i<c-1),\qquad Sh_{r,c-1}=h_{r+1,0}.
\]
Thus $S$ is nilpotent with a single Jordan block of size $r_*c$,
$h_{0,0}$ is a cyclic vector, and
\begin{equation}\label{eq:row-shift}
 S^ch_{r,i}=h_{r+1,i}\qquad(0\le r<r_*,\ 0\le i<c).
\end{equation}
One application of $S$ advances one place along the chain, and $c$
applications move down one row. We choose the heads to prescribe the
action of $S^c$. The gap scales and row length serve a different purpose.
A small $\gamma_r$ makes the first gap vector small at the exit from
the head. At the other end of the row, the coefficient taking
$\phi_{r,c-1}$ to $h_{r+1,0}$ is $(\gamma_r\rho^{c-1})^{-1}$,
which can be made small by increasing $c$. If
$\rho=(1+\tau)^{1/d}$ with $\tau > 0$, the gain over any $k\le d$ consecutive
steps inside a gap is only $\rho^k\le1+\tau$.

\begin{lemma}[The action on the coordinates]\label{lem:coordinates}
\textup{(a) One step.} In the gap of row $r$,
\begin{equation}\label{eq:step-gap}
 S\phi_{r,i}=\rho\,\phi_{r,i+1}\quad(n_r\le i<c-1),\qquad
 S\phi_{r,c-1}=\frac{h_{r+1,0}}{\gamma_r\rho^{c-1}} .
\end{equation}
On a copy head,
\begin{equation}\label{eq:step-copy}
 SJ_rv=J_rtv+\frac{\xi_{d-1}(v)}{s_r}\,g_{r,d}\qquad(v\in K).
\end{equation}
On a recursion head, $S\phi_{r,i}=\phi_{r,i+1}$ for $0\le i<n_r-1$
(an empty range if $n_r=1$), and
\begin{equation}\label{eq:step-rec}
 S\phi_{r,n_r-1}=\frac1{\Gamma_r}\Bigl(g_{r,n_r}
 -\sum_{j=0}^{\ell}a_{r,j}\,h_{r-1,n_r+j}\Bigr).
\end{equation}

\textup{(b) One row.} In the gap of row $r$,
$S^c\phi_{r,i}=(\gamma_r\rho^i)^{-1}h_{r+1,i}$. On a copy head,
$S^cJ_rt^ie=s_r^{-1}h_{r+1,i}$. On a recursion head,
\begin{equation}\label{eq:row-rec-shift}
 S^c\phi_{r,i}=\frac1{\Gamma_r}\Bigl(h_{r+1,i}
 -\sum_{j=0}^{\ell}a_{r,j}\,h_{r,i+j}\Bigr)\qquad(0\le i<n_r).
\end{equation}
\end{lemma}

\begin{proof}
(a) The formulas \eqref{eq:step-gap} express $Sg_{r,i}=g_{r,i+1}$ and
$Sg_{r,c-1}=h_{r+1,0}$. On a copy head, $S$ maps $s_rJ_rt^ie$ to
$s_rJ_rt^{i+1}e$ for $i<d-1$, and to $h_{r,d}=g_{r,d}$ for $i=d-1$,
while $t^de=0$; this is \eqref{eq:step-copy}. On a recursion head,
%% REV[07]
apply $S$ to \eqref{eq:row-rec}. Since $i+j\le d-1+\ell\le c-2$ (this
is where the assumption $c\ge d+\ell+1$ is used), each
$h_{r-1,i+j}$ is mapped to $h_{r-1,i+j+1}$, and so
\[
 \Gamma_rS\phi_{r,i}=h_{r,i+1}-\sum_ja_{r,j}h_{r-1,i+1+j}.
\]
If $i+1<n_r$, the right-hand side is $\Gamma_r\phi_{r,i+1}$ by
\eqref{eq:row-rec}. If $i+1=n_r$, then $h_{r,n_r}=g_{r,n_r}$, which
gives \eqref{eq:step-rec}.

(b) Apply \eqref{eq:row-shift} to $g_{r,i}$, to $s_rJ_rt^ie$, and to
the two sides of \eqref{eq:row-rec}.
\end{proof}

\subsection{The comparison operator and low powers}

Let $D$ be the operator on $E$ which leaves invariant the span of each
head and of each gap, and acts there as follows: as $J_rtJ_r^*$ on a
copy head, as the truncated shift of weight $1$ on a recursion head,
and as the truncated shift of weight $\rho$ on a gap (with respect to
the coordinates $\phi_{r,i}$). By Lemma~\ref{lem:coordinates}(a), $S$
and $D$ agree except on the last coordinate of each recursion head, on
the last coordinate of each row but the last, and on the copy heads,
where they differ by a rank-one map.
%% REV[08]
(On the last coordinate of the last row both operators vanish, by the
convention $h_{r_*,i}=0$.) These exceptional coordinates and copy
heads span mutually orthogonal subspaces, and $S-D$ vanishes on the
orthogonal complement of their sum; so $S-D$ is the sum of the
corresponding rank-one maps. Hence
\begin{equation}\label{eq:rank}
 \rank(S-D)\le2r_*-1,\qquad\norm{S-D}\le\beta,
\end{equation}
where the rank bound is independent of the row length $c$ and the
\emph{boundary sum} $\beta$ is the sum of the norms of these rank-one maps:
\begin{equation}\label{eq:boundary-sum}
 \beta=\sum_{\text{copy heads}}\frac{\norm{\xi_{d-1}}\,\gamma_r\rho^d}{s_r}
 +\sum_{\text{recursion heads}}\frac{1}{\Gamma_r}
   \Bigl\lVert g_{r,n_r}-\sum_{j=0}^{\ell}a_{r,j}h_{r-1,n_r+j}\Bigr\rVert
 +\sum_{r<r_*-1}\frac{\norm{h_{r+1,0}}}{\gamma_r\rho^{c-1}} .
\end{equation}
The rank bound is not used in the sequel; it records that $S$ is a
perturbation of the explicit operator $D$ whose rank does not depend on
the row length. The powers of $D$ are easy to compute, and the next
lemma shows how the first $d$ of them approximate the low powers of
$S$.

\begin{lemma}[Low powers]\label{lem:low-power}
%% V12[1]
Let $\tau>0$ and suppose that $\rho^d\le1+\tau$. Put
$B=\max\{1+\tau,\max_{0\le k<d}\norm{t^k}\}$, and suppose that
$\beta\le\delta$, where $2dB^2\delta\le\eta\le1$. Then for every
polynomial $p$ of degree at most $d$ and each copy head $J_rK$,
\begin{align}
 \norm{p(S)-p(D)}&\le\eta\one p,\label{eq:low-diff}\\
 \norm{p(S)}&\le\max\{\norm{p(t)},(1+\tau)\one p\}+\eta\one p,
       \label{eq:low-norm}\\
 \max\bigl\{\norm{p(S)J_r-J_rp(t)},\,
             \norm{p(S)^*J_r-J_rp(t)^*}\bigr\}
       &\le\eta\one p,\label{eq:low-inter}\\
 \Bigl\lVert p(S)-\sum_{\text{copy heads}}J_rp(t)J_r^*\Bigr\rVert
       &\le(1+\tau+\eta)\one p.\label{eq:low-comp}
\end{align}
In particular $\norm S\le\max\{\norm t,1+\tau\}+\eta$.
\end{lemma}

\begin{proof}
On a recursion head or a gap, the $k$th power of $D$ has norm at most
$\rho^k\le1+\tau$ for $0\le k\le d$. On a copy head it is $t^k$ in
isometric coordinates, and $t^d=0$. So $\norm{D^k}\le B$ for
$0\le k\le d$. We claim that $\norm{S^k}\le2B$ for $0\le k\le d$. This
holds for $k=0$. If it holds for all $j<k\le d$, the identity
\[
 S^k-D^k=\sum_{j=0}^{k-1}D^{k-1-j}(S-D)S^j
\]
%% REV[09a]
and \eqref{eq:rank} give
$\norm{S^k-D^k}\le k\cdot B\cdot\delta\cdot2B=2kB^2\delta\le\eta$
(here $k\le d$ is used), and
hence $\norm{S^k}\le B+\eta\le2B$, since $\eta\le1<1+\tau\le B$. Summing the bounds
$\norm{S^k-D^k}\le\eta$ with the weights $\abs{p_k}$ proves
\eqref{eq:low-diff}. The other three estimates follow from
\eqref{eq:low-diff} and the action of $p(D)$ on its reducing
subspaces.
%% REV[09b]
The span of each head and of each gap reduces $D$, that is, it is
invariant under $D$ and under $D^*$, and $E$ is the orthogonal sum of
these subspaces. Hence on a copy head $p(D)J_r=J_rp(t)$ and
$p(D)^*J_r=J_rp(t)^*$; together with \eqref{eq:low-diff}, applied to
$p(S)-p(D)$ and to its adjoint, this gives \eqref{eq:low-inter}. The
restrictions of $p(D)$ to the other heads and to the gaps have norm at
most $\sum_k\abs{p_k}\rho^k\le(1+\tau)\one p$. Since $p(D)$ is the
orthogonal sum of its restrictions, this gives \eqref{eq:low-norm} and
\eqref{eq:low-comp}.
The last assertion is \eqref{eq:low-norm} for $p(z)=z$.
\end{proof}

\section{The separation step}\label{sec:separation}

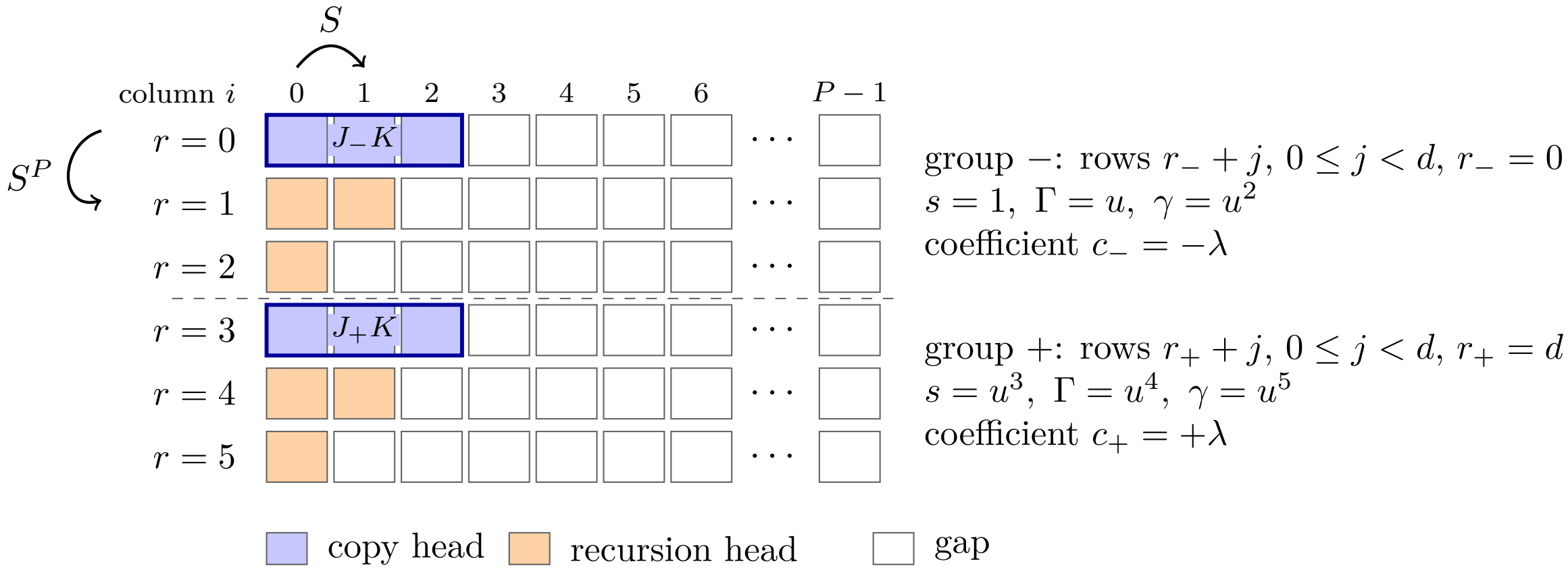
\begin{figure}[htbp]
\centering
\begin{tikzpicture}[x=0.66cm,y=0.62cm,
  cell/.style={draw=black!60,line width=0.4pt},
  copy/.style={cell,fill=blue!22},
  rec/.style={cell,fill=orange!35},
  gap/.style={cell,fill=white}]
\foreach \r/\h/\k in {0/3/copy,1/2/rec,2/1/rec,3/3/copy,4/2/rec,5/1/rec}{
  \foreach \i in {0,...,6}{
    \pgfmathtruncatemacro{\ishead}{\i<\h ? 1 : 0}
    \ifnum\ishead=1 \draw[\k] (\i,-\r) rectangle ++(0.9,0.8);
    \else \draw[gap] (\i,-\r) rectangle ++(0.9,0.8); \fi}
  \node at (7.55,-\r+0.4) {$\cdots$};
  \draw[gap] (8.2,-\r) rectangle ++(0.9,0.8);
  \node[anchor=east,font=\small] at (-0.25,-\r+0.4) {$r=\r$};
}
\draw[blue!60!black,line width=1.1pt] (0,0) rectangle (2.9,0.8);
\draw[blue!60!black,line width=1.1pt] (0,-3) rectangle (2.9,-2.2);
\node[font=\scriptsize,fill=blue!22,inner sep=0.7pt] at (1.45,0.4) {$J_-K$};
\node[font=\scriptsize,fill=blue!22,inner sep=0.7pt] at (1.45,-2.6) {$J_+K$};
\foreach \i/\lab in {0/0,1/1,2/2,3/3,4/4,5/5,6/6}{\node[font=\scriptsize] at (\i+0.45,1.15) {$\lab$};}
\node[font=\scriptsize] at (8.65,1.15) {$P-1$};
\node[font=\scriptsize,anchor=east] at (-0.25,1.15) {column $i$};
\draw[dashed,black!60] (-1.4,-2.1) -- (9.3,-2.1);
\draw[->,thick] (0.45,1.55) .. controls (0.8,2.0) and (1.1,2.0) .. (1.45,1.55)
   node[midway,above,font=\small] {$S$};
\draw[->,thick] (-2.45,0.55) .. controls (-3.1,0.35) and (-3.1,-0.75) .. (-2.45,-0.55)
   node[midway,left,font=\small] {$S^P$};
\node[anchor=west,font=\small,align=left] at (9.55,-0.6)
  {group $-$: rows $r_-+j$, $0\le j<d$, $r_-=0$\\ $s=1,\ \Gamma=u,\ \gamma=u^2$\\ coefficient $c_-=-\lambda$};
\node[anchor=west,font=\small,align=left] at (9.55,-3.6)
  {group $+$: rows $r_++j$, $0\le j<d$, $r_+=d$\\ $s=u^3,\ \Gamma=u^4,\ \gamma=u^5$\\ coefficient $c_+=+\lambda$};
\draw[copy] (0,-6.3) rectangle ++(0.6,0.5); \node[anchor=west,font=\small] at (0.7,-6.05) {copy head};
\draw[rec] (3.6,-6.3) rectangle ++(0.6,0.5); \node[anchor=west,font=\small] at (4.3,-6.05) {recursion head};
\draw[gap] (9.0,-6.3) rectangle ++(0.6,0.5); \node[anchor=west,font=\small] at (9.7,-6.05) {gap};
\end{tikzpicture}
\caption{The grid of the separation step (Proposition~\ref{prop:sep-step})
for $d=3$. Each box is one coordinate $\phi_{r,i}$. The copy heads
(framed, columns $0\le i<d$) carry $J_-K$ (row $0$) and $J_+K$
(row $d$); in the row $r_\pm+j$ the
recursion head has length $d-j$, and
$h_{r_\pm+j,i}=c_\pm h_{r_\pm+j-1,i+1}+\Gamma\phi_{r_\pm+j,i}$ there. In the
gaps $h_{r,i}=\gamma\rho^i\phi_{r,i}$. The operator $S$ moves one box
to the right along the chain basis, and $S^P$ moves one row down; on
the copy heads $S^PJ_\pm\approx c_\pm J_\pm t$.}
\label{fig:separation}
\end{figure}

The separation step produces two orthogonal copies of a block on which
polynomial tests can be chosen independently. The new matrix $S$ acts
approximately as $t$ on both copies, while a high power $S^P$ acts
approximately as $-\lambda t$ on the first and as $+\lambda t$ on the
second. The square of $S^P/\lambda$ then has the same sign on both
copies and its product with $S$ has opposite signs; adding and
subtracting these two polynomials in $S$ separates the two copies of
$t^2$. This is why the tests below are polynomials divisible by $z^2$.
The grid used in the proof is shown in Figure~\ref{fig:separation}.

\begin{proposition}[Two-ended separation]\label{prop:sep-step}
Let $(K,t,e)$ be a block of dimension $d\ge1$, and let
$0<\tau,\eta\le1$ and $\lambda\ge2$.
There is an integer $P_0\ge d+2$ with the following property. For
every integer $P\ge P_0$ there are a Hilbert space $E$ of dimension
$2dP$, isometries $J_-,J_+\colon K\to E$ with orthogonal ranges, a
block $(E,S,J_-e)$ and an operator $D$ on $E$ such that the following
hold.
\begin{enumerate}[label=\textup{(\alph*)}]
\item \emph{Comparison.} The subspaces $J_\pm K$ reduce $D$, and
 $DJ_\pm=J_\pm t$. On $(J_-K\oplus J_+K)^\perp$, $D$ is an orthogonal
 sum of truncated shifts of weight $1$ or
 $\rho=(1+\tau)^{1/d}$.
 The isometry $V=(J_-+J_+)/\sqrt2$
 satisfies $DV=Vt$.
\item \emph{Low powers.} $\norm{S-D}\le\eta$, and the estimates
 \eqref{eq:low-diff}--\eqref{eq:low-comp} hold for every polynomial
 $p$ of degree at most $d$, with the two copy heads $J_-K$ and $J_+K$.
\item \emph{A long power.}
 $\norm{S^P-\lambda(J_+tJ_+^*-J_-tJ_-^*)}\le2$.
\item \emph{Splitting.} Put $B=\max\{1+\tau,\max_{0\le k<d}\norm{t^k}\}$
 and $\varpi=(3B+2)/\lambda+\eta B/2$. Let $\theta>0$, and let
 $p_\pm\in z^2\CC[z]$ be polynomials of degree less than $d$ with
 $\one{p_\pm}\le\theta$ and $\norm{p_\pm(t)}\le1$. There is
 $g\in z^2\CC[z]$ of degree less than $2dP$ with
 $\one g\le2\theta/\lambda$, $\norm{g(S)}\le1$ and
 \[
  \norm{g(S)-J_+p_+(t)J_+^*-J_-p_-(t)J_-^*}
  \le4\theta\bigl[(B+1)\varpi+\eta B\bigr].
 \]
\item \emph{Reach.} For every $\theta'>0$ there is $\mu>0$ with the
 following property. If $v,w\in E$ satisfy $\norm v,\norm w\le2$ and
 $\norm{\sqrt2J_-^*v},\norm{\sqrt2J_+^*w}\ge\frac12$, then there is
 $g\in z^2\CC[z]$ of degree less than $2dP$ with $\one g\le\theta'$,
 $\norm{g(S)}\le1$ and $\re\ip{g(S)v}{w}\ge\mu$.
\end{enumerate}
The zero polynomial is allowed wherever a degree bound occurs. The
bounds in \textup{(b)--(d)} do not depend on $P$,
%% REV[10]
whereas the number $\mu$ in \textup{(e)} depends on $P$ (and on the
block and on $\theta'$).
\end{proposition}

\begin{proof}
\emph{Step 1: the grid.} We use the scheme of
Section~\ref{subsec:grid} with $2d$ rows of length $P$, $\ell=1$ and
$\rho=(1+\tau)^{1/d}$. The rows form two groups of $d$ rows each; the
first rows of the groups are $r_-=0$ and $r_+=d$, and they have copy
heads with isometries $J_-$ and $J_+$. The row $r_\pm+j$, $1\le j<d$,
has a recursion head of length $d-j$ with the polynomial
$a(z)=c_\pm z$, where $c_\pm=\pm\lambda$. Multiplication by $z$
uses column $i+1$ of the preceding row to form column $i$ of the new
head. The head therefore loses one column at each step and ends with
a single column in the last row of each group.
The scales are powers of one number $u\in(0,1)$, fixed at the
beginning of Step~2:
\[
\begin{array}{c|c|c|c|c|c}
 \text{group}&\text{first row}&\text{copy scale }s&\text{coefficient}&
              \text{head scale }\Gamma&\text{gap scale }\gamma\\ \hline
 -&r_-=0&1&c_-=-\lambda&u&u^2\\
 +&r_+=d&u^3&c_+=+\lambda&u^4&u^5
\end{array}
\]
Thus, for $0\le j<d$ and $0\le i<P$ (see Figure~\ref{fig:separation}),
\begin{equation}\label{eq:sep-rows}
\begin{aligned}
 h_{r_\pm,i}&=sJ_\pm t^ie &&(i<d),\\
 h_{r_\pm+j,i}&=c_\pm\,h_{r_\pm+j-1,i+1}+\Gamma\phi_{r_\pm+j,i}&&(j\ge1,\ i+j<d),\\
 h_{r_\pm+j,i}&=\gamma\rho^i\phi_{r_\pm+j,i}&&(i+j\ge d).
\end{aligned}
\end{equation}
The ratio $\Gamma/s=u$ controls the error of $S^P$ on each copy head,
and $\gamma/\Gamma=u$ controls the contribution of each recursion head
to the boundary sum. The copy scale of the second group divided by the
gap scale of the first is also $u$. This controls the part of $S^P$
that carries gap coordinates of the first group into the second copy head. Let $S$ and $D$ be the operators of Section~\ref{sec:rows}.
Part~(a) holds by the definition of $D$.

\emph{Step 2: the choice of $u$ and $P_0$, and the boundary sum.}
Put
\[
 C_1=\max\{(1+\tau)\kappa,(1+\tau)(1+\lambda)\},\qquad
 M_0=(1+\lambda)^d(\kappa'+1),
\]
\[
 C_2=2\kappa(3+\kappa')+2d^2\bigl[(1+\tau)(1+\lambda)+\kappa'\bigr]
\]
(the constant $C_2$ is used in Step~3). These numbers depend only on
$d$, $\tau$, $\lambda$, $\kappa$ and $\kappa'$. Fix $u\in(0,1)$
with
\[
 (4d-1)C_1u\le\frac{\eta}{2dB^2}\qquad\text{and}\qquad C_2u\le1,
\]
where $B$ is as in Lemma~\ref{lem:low-power}. Then let $P_0\ge d+2$ be
so large that $M_0\le u^6\rho^{P_0-1}$, and let $P\ge P_0$; thus
$M_0\le u^6\rho^{P-1}$.

We estimate the three sums in
\eqref{eq:boundary-sum}. A copy head contributes at most
$\kappa\gamma\rho^d/s\le(1+\tau)\kappa u^2$. For the recursion head of
row $r_\pm+j$, the vector in \eqref{eq:boundary-sum} is
$g_{r_\pm+j,d-j}-c_\pm\,h_{r_\pm+j-1,d-j+1}$. The second term is a gap vector of
row $r_\pm+j-1$, whose head has length $d-j+1$.
%% REV[11]
Both terms are multiples of coordinate vectors, in the columns $d-j$
and $d-j+1$, which are at most $d$ because $j\ge1$. Their norms are
therefore at most $\gamma\rho^d\le(1+\tau)\gamma$ and
$\lambda\gamma\rho^d\le\lambda(1+\tau)\gamma$, so the contribution is
at most $(1+\tau)(1+\lambda)\gamma/\Gamma=(1+\tau)(1+\lambda)u$. For the row
ends, iterate \eqref{eq:sep-rows}:
$h_{r_\pm+j,0}=c_\pm^jh_{r_\pm,j}+\Gamma\sum_{k<j}c_\pm^k\phi_{r_\pm+j-k,k}$, so that
\[
 \norm{h_{r_\pm+j,0}}\le\lambda^js\kappa'+\Gamma\sum_{k<j}\lambda^k
 \le M_0\qquad(0\le j<d).
\]
This bounds the first vector of every row. For $j=0$ in the second
group it is the vector $h_{d,0}=u^3J_+e$, of norm at most
%% V13[3]
$\kappa'\le M_0$, which is the image under $S$ of the last chain
vector $h_{d-1,P-1}$ of row $d-1$. This chain vector lies in the gap
of its row, so $h_{d-1,P-1}=u^2\rho^{P-1}\phi_{d-1,P-1}$, and the image
of the last coordinate itself is
\[
 S\phi_{d-1,P-1}=\frac{h_{d,0}}{u^2\rho^{P-1}}=u\,\rho^{-(P-1)}J_+e ;
\]
the factor $\rho^{-(P-1)}$ is what makes this boundary map small when
the rows are long. In general, the gap scale of a row is $u^2$ in the
first group (including row $d-1$) and $u^5$ in the second, hence at
least $u^5$ in all cases.
Since $M_0\le u^6\rho^{P-1}$, every row end therefore contributes at
most $M_0/(u^5\rho^{P-1})\le u$. There are $2$ copy heads,
$2(d-1)$ recursion heads and $2d-1$ row ends, and each contributes at
most $C_1u$. Altogether
\[
 \beta\le(4d-1)C_1u\le\frac{\eta}{2dB^2},
\]
and \eqref{eq:rank} and Lemma~\ref{lem:low-power} give~(b).

\emph{Step 3: one whole row.} We compute $S^P$ on the coordinates by
Lemma~\ref{lem:coordinates}(b). Let
\[
 Z=J_+tJ_+^*-J_-tJ_-^* .
\]
\emph{Copy heads.} $S^PJ_\pm t^ie=s^{-1}h_{r_\pm+1,i}$. If $i<d-1$, this
differs from $c_\pm J_\pm t^{i+1}e$ by $(\Gamma/s)\phi_{r_\pm+1,i}$, of norm
$u$. If $i=d-1$ and $d\ge2$, the target $c_\pm J_\pm t^de$ vanishes and
$s^{-1}h_{r_\pm+1,d-1}$ is a gap vector of norm at most
$(1+\tau)\gamma/s=(1+\tau)u^2$. If $d=1$
there are no recursion rows: $S^PJ_-e=u^3J_+e$ and $S^PJ_+e=0$. In all
cases $\norm{(S^PJ_\pm-c_\pm J_\pm t)t^ie}\le(3+\kappa')u$ for
$i<d$, and hence
\begin{equation}\label{eq:sep-copy}
 \norm{S^PJ_\pm-c_\pm J_\pm t}\le\kappa(3+\kappa')u .
\end{equation}
\emph{Recursion heads.} For $j\ge1$ and $i+j<d$,
\eqref{eq:row-rec-shift} reads
$S^P\phi_{r_\pm+j,i}=\Gamma^{-1}(h_{r_\pm+j+1,i}-c_\pm\,h_{r_\pm+j,i+1})$. If
$i+j+1<d$, this is $\phi_{r_\pm+j+1,i}$, by \eqref{eq:sep-rows}. If
$i+j+1=d$, then $h_{r_\pm+j,i+1}$ is a gap vector of norm at most
$(1+\tau)\gamma$, and $h_{r_\pm+j+1,i}$ is a gap vector of norm at most
$(1+\tau)\gamma$ if $j<d-1$, the vector $h_{d,0}=u^3J_+e$ if $j=d-1$ in the
first group, and $0$ if $j=d-1$ in the second group. So in this case
$\norm{S^P\phi_{r_\pm+j,i}}\le[(1+\tau)(1+\lambda)+\kappa']u$.

\emph{Gaps.} $S^P\phi_{r,i}=(\gamma_r\rho^i)^{-1}h_{r+1,i}$. If
the rows $r$ and $r+1$ belong to the same group, this is
$\phi_{r+1,i}$, because the heads become shorter. For $r=d-1$ it is
$u^3\phi_{d,i}$ if $i\ge d$, and $u\rho^{-i}J_+t^ie$, of norm at most
$\kappa'u$, if $1\le i<d$. For $r=2d-1$ it is $0$.

Write $r=r_\pm+j$, where $0\le j<d$ is the row offset in its group.
Define $Y$ on the coordinates by
\[
Y\phi_{r,i}=
\begin{cases}
 \phi_{r+1,i}, & j<d-1,\quad i\ge d-j,\\
 \phi_{r+1,i}, & 1\le j<d-1,\quad i<d-j-1,\\
 u^3\phi_{d,i}, & r=d-1,\quad i\ge d,\\
 0, & \text{otherwise}.
\end{cases}
\]
The first two cases are the gaps and the interiors of recursion heads
within a group. The third is the gap above the next group in columns
$i\ge d$.
The non-zero columns of $Y$ are multiples, of modulus at most one, of
distinct coordinate vectors, so $\norm Y\le1$. The operator
$X=S^P-\lambda Z-Y$ vanishes on the coordinates $\phi_{r,i}$ with
$i\ge d$. By \eqref{eq:sep-copy} its restrictions to $J_-K$ and to
$J_+K$ have norms at most $\kappa(3+\kappa')u$, and each of the remaining
%% REV[12a]
coordinates (those with $i<d$ outside the copy heads; there are
$2d(d-1)<2d^2$ of them) is mapped to a vector of
norm at most $[(1+\tau)(1+\lambda)+\kappa']u$. Hence
$\norm X\le C_2u$, with $C_2$ as in Step~2. Since $C_2u\le1$, we get $\norm{S^P-\lambda Z}\le\norm Y+\norm X\le2$,
which is~(c).
%% REV[12b]
Table~\ref{tab:step3} lists all the cases of this step; every
coordinate $\phi_{r,i}$ occurs in exactly one of its rows.

\begin{table}[htbp]
\centering\small
\begin{tabular}{@{}>{\raggedright\arraybackslash}p{0.34\textwidth}>{\raggedright\arraybackslash}p{0.26\textwidth}>{\raggedright\arraybackslash}p{0.10\textwidth}>{\raggedright\arraybackslash}p{0.22\textwidth}@{}}
\toprule
Coordinates $\phi_{r,i}$, $r=r_\pm+j$ & $S^P\phi_{r,i}$ & $Y\phi_{r,i}$ & bound for $X$\\
\midrule
copy heads: $j=0$, $i<d$ & see \eqref{eq:sep-copy} & $0$ & $\norm{X|_{J_\pm K}}\le\kappa(3+\kappa')u$\\
gaps inside a group: $j<d-1$, $i\ge d-j$ & $\phi_{r+1,i}$ & $\phi_{r+1,i}$ & $X\phi_{r,i}=0$\\
interior of a recursion head: $1\le j<d-1$, $i<d-j-1$ & $\phi_{r+1,i}$ & $\phi_{r+1,i}$ & $X\phi_{r,i}=0$\\
last coordinate of a recursion head: $j\ge1$, $i=d-j-1$ & $\Gamma^{-1}(h_{r+1,i}-c_\pm h_{r,i+1})$ & $0$ & $\norm{X\phi_{r,i}}\le[(1+\tau)(1+\lambda)+\kappa']u$\\
gap of row $d-1$, columns $i\ge d$ & $u^3\phi_{d,i}$ & $u^3\phi_{d,i}$ & $X\phi_{r,i}=0$\\
gap of row $d-1$, columns $1\le i<d$ & $u\rho^{-i}J_+t^ie$ & $0$ & $\norm{X\phi_{r,i}}\le\kappa'u$\\
gap of row $2d-1$ & $0$ & $0$ & $X\phi_{r,i}=0$\\
\bottomrule
\end{tabular}
\caption{Step~3 of the proof of Proposition~\ref{prop:sep-step}: the
action of $S^P$, of $Y$ and of $X=S^P-\lambda Z-Y$ on the coordinates.
The operator $Z$ vanishes outside the copy heads, where
$\lambda ZJ_\pm=c_\pm J_\pm t$. Outside the copy heads, $X$ is
non-zero on at most $3(d-1)$ coordinates.}
\label{tab:step3}
\end{table}

\emph{Step 4: splitting.} Put $D_\pm=J_\pm t^2J_\pm^*$ and
$R=S^P/\lambda$. Since the two copies are orthogonal,
%% REV[13]
$Z^2=D_++D_-$ and $DZ=D_+-D_-$. Moreover $\norm Z=\norm t\le B$ (if $d=1$, then $t=0$ and $Z=0$), so by (b)
$\norm{(S-D)Z}\le\eta B$, $\norm{R-Z}\le2/\lambda$ by (c), and
$\norm S\le B+1$ by (b). As $\lambda\ge2$,
\begin{align*}
 \norm{R^2-(D_++D_-)}
   &\le2\norm Z\norm{R-Z}+\norm{R-Z}^2\le(4B+2)/\lambda,\\
 \norm{SR-(D_+-D_-)}
   &\le\norm S\norm{R-Z}+\norm{(S-D)Z}\le(2B+2)/\lambda+\eta B .
\end{align*}
Hence the operators $R_\pm=(R^2\pm SR)/2$ satisfy
$\norm{R_\pm-D_\pm}\le\varpi$. They are polynomials in $S$: $R_\pm$ is
the value at $S$ of $(\lambda^{-2}z^{2P}\pm\lambda^{-1}z^{P+1})/2$,
which is divisible by $z^2$ and has coefficient norm at most
$1/\lambda$.

%% V12[2]
Write $p_\pm=z^2\tilde p_\pm$, so that
$\one{\tilde p_\pm}\le\theta$. Then $\norm{t^2}\le B$ (if $d\le2$,
then $t^2=0$) and
$\norm{\tilde p_\pm(t)}\le B\theta$, and \eqref{eq:low-norm} gives
$\norm{\tilde p_\pm(S)}\le(B+1)\theta$. By \eqref{eq:low-inter},
\[
 \norm{\tilde p_\pm(S)R_\pm-J_\pm p_\pm(t)J_\pm^*}
 \le(B+1)\theta\varpi
   +\norm{(\tilde p_\pm(S)J_\pm-J_\pm\tilde p_\pm(t))\,t^2J_\pm^*}
 \le\theta\bigl[(B+1)\varpi+\eta B\bigr].
\]
Let $G_0=\tilde p_+(S)R_++\tilde p_-(S)R_-$ and
$A_0=J_+p_+(t)J_+^*+J_-p_-(t)J_-^*$; the latter is a contraction, and
$\norm{G_0-A_0}\le2\theta[(B+1)\varpi+\eta B]$. The operator $G_0$
is the value at $S$ of a polynomial divisible by $z^2$ with
coefficient norm at most $2\theta/\lambda$.
Take its residue modulo $z^{2dP}$ and divide it by
$\max\{1,\norm{G_0}\}$; let $g$ be the result. Then
$\norm{g(S)-G_0}=\max\{\norm{G_0}-1,0\}\le\norm{G_0-A_0}$, since $A_0$
is a contraction, and (d) follows. (If $d\le2$, then $p_\pm=0$, because
$p_\pm$ is divisible by $z^2$ and has degree less than $d$; the
construction then gives $g=0$.)

\emph{Step 5: reach.} Number the chain basis by $rP+i$, and put
$k_0=(d-1)P+1$. Every chain vector of index at least $k_0$ is
%% REV[14a]
orthogonal to $J_-K$: in the first group, a head vector $h_{j,i}$
has $i+j<d$, hence index at most $(d-1)P$; the other chain vectors of
that group are multiples of gap coordinates; and the chain vectors of
the second group lie in the span of its coordinates. Therefore
$\ran S^{k_0}\perp J_-K$. On the other hand the vectors
$h_{d,0},\ldots,h_{d,d-1}$ span $J_+K$ and have indices at least
$dP\ge k_0+1$, so $J_+K\subseteq\ran S^{k_0+1}$.

Let $v,w$ be as in (e). Since $J_-^*v\ne0$, the first non-zero
coefficient of $v$ in the chain basis has an index $k<k_0$. Write
$v=S^kf(S)h_{0,0}$ with $f(0)\ne0$. Since $S$ is nilpotent, $f(S)$ is
invertible and its inverse is a polynomial in $S$, so
\[
 \{g(S)v:g\in z^2\CC[z]\}=\ran S^{k+2}\supseteq\ran S^{k_0+1}
 \supseteq J_+K.
\]
Take $g_0\in z^2\CC[z]$ with $g_0(S)v=J_+J_+^*w$; then
$\ip{g_0(S)v}{w}=\norm{J_+^*w}^2>0$. Reducing $g_0$ modulo $z^{2dP}$
and multiplying it by a small positive number gives a polynomial
$g_{v,w}$ with $\one{g_{v,w}}\le\theta'$, $\norm{g_{v,w}(S)}\le1$ and
$\re\ip{g_{v,w}(S)v}{w} =: \mu_{v,w} >0$. By continuity, the real part of the
pairing with $g_{v,w}(S)$ is at least $\mu_{v,w}/2$ on an open
neighbourhood $N_{v,w}$ of $(v,w)$ in $E\times E$. The set
\[
\left\{(v,w) \in E\times E: \norm v,\norm w\le2 \text{ and } \norm{\sqrt2J_-^*v},\norm{\sqrt2J_+^*w}\ge\frac12 \right\}
\]
%% REV[14c]
is compact, being closed and bounded in the finite-dimensional space
$E\times E$, and contains $(J_-\psi,J_+\psi)$ for every unit vector
$\psi\in K$. It is covered by the open sets $N_{v,w}$; choose a finite
subcover $N_{v_1,w_1},\ldots,N_{v_s,w_s}$. Since the set is
non-empty, $s\ge1$, and $\mu=\frac12\min_{1\le i\le s}\mu_{v_i,w_i}>0$
has the required property: every pair $(v,w)$ of the set lies in some
$N_{v_i,w_i}$, and then $g=g_{v_i,w_i}$ satisfies
$\re\ip{g(S)v}{w}\ge\mu_{v_i,w_i}/2\ge\mu$. The number $\mu$ is
obtained by compactness, and no lower estimate for it is available; it
depends on $\theta'$ and on the whole block $(E,S,J_-e)$, in particular
on $P$.
\end{proof}

%% REV[15]
%% V13[4a]
\emph{Three comments on Proposition~\ref{prop:sep-step}.} The first two
concern features of the separation step which may look paradoxical at
first sight; both are essential in Section~\ref{sec:tower}. The third
shows that the reach constants of part~(e) are necessarily small.

\emph{Small norm, large powers.} The operator $S$ is a small
perturbation of $D$: by part~(b),
$\norm S\le\max\{\norm t,1+\tau\}+\eta$ and, since
$D^dJ_\pm=J_\pm t^d=0$, also $\norm{S^dJ_\pm}\le\eta$. Nevertheless
part~(c) gives $\norm{S^P}\ge\lambda\norm t-2$, which is large when
$\lambda$ is large and $t\ne0$. The explanation is that $S^d$ maps a
copy head into the gap of its row: $S^dJ_\pm t^ie$ is the gap vector
$(\gamma/s)\rho^{d+i}\phi_{r_\pm,d+i}$, of norm about $u^2$. Each
further application of $S$ multiplies a gap vector by $\rho$, and
after $P$ steps in all the chain has reached the next row, where
$S^PJ_\pm t^ie=s^{-1}h_{r_\pm+1,i}=c_\pm J_\pm t^{i+1}e+u\,\phi_{r_\pm+1,i}$
for $i<d-1$. The growth by a power of $\rho$ along the gap makes this
possible, and $\rho=(1+\tau)^{1/d}$ is so close to $1$ that this
growth is not seen by the powers $S^k$ with $k\le d$
(Lemma~\ref{lem:low-power}). Note that the bound in (c) does not
depend on $\lambda$; the price for a large $\lambda$ is a large
minimal row length $P_0$.

\emph{Small coefficients, large values.} The polynomial $g$ in part~(d)
has coefficient norm at most $2\theta/\lambda$, smaller than that of
$p_\pm$ by the factor $2/\lambda$, although $g(S)$ is as large as
$p_\pm(t)$. The reason is that $g$ is built from the high powers
$z^{2P}$ and $z^{P+1}$ with coefficients of order $\lambda^{-2}$ and
%% V13[4b]
$\lambda^{-1}$, while, for $d\ge3$, the operators $S^{2P}$ and
$S^{P+1}$ have norms of order $\lambda^2$ and $\lambda$. More
precisely, for $d\ge3$ their compressions to the two copies are exactly
\[
 J_\pm^*S^{2P}J_\pm=\lambda^2t^2,\qquad J_\pm^*S^{P+1}J_\pm=\pm\lambda t^2 .
\]
Indeed, let $a=r_\pm$ be the first row of a group, with copy scale $s$.
By \eqref{eq:row-shift}, $S^{2P}h_{a,i}=h_{a+2,i}$ and
$S^{P+1}h_{a,i}=h_{a+1,i+1}$ for $i<d$, and the rows $a+1$ and $a+2$
belong to the same group because $d\ge3$. If $i<d-2$, projecting the
recursion in \eqref{eq:sep-rows} onto $J_\pm K$ once, respectively
twice, gives
\[
 J_\pm^*h_{a+1,i+1}=c_\pm s\,t^{i+2}e,\qquad
 J_\pm^*h_{a+2,i}=c_\pm^2s\,t^{i+2}e ,
\]
since the coordinates of the rows $a+1$ and $a+2$ are orthogonal to
$J_\pm K$. If $i\ge d-2$, both vectors are gap vectors, hence orthogonal
to $J_\pm K$, and $t^{i+2}e=0$. As $h_{a,i}=sJ_\pm t^ie$, this proves
the two identities on the cyclic basis. Since $t^2\ne0$ when $d\ge3$,
parts~(b) and~(c) now give, for every admissible $\eta$,
\[
 \lambda^2\norm{t^2}\le\norm{S^{2P}}\le(\lambda\norm t+2)^2,\qquad
 \lambda\norm{t^2}\le\norm{S^{P+1}}\le(B+1)(\lambda\norm t+2).
\]
(For $d\le2$ there is nothing to split, because then $p_\pm=0$; for
$d=1$ even $S^{2P}=0$, since $\dim E=2P$.) For instance, for $d=3$ the admissible
polynomials are $p_\pm=a_\pm z^2$ with $\abs{a_\pm}\le\theta$ and
$\abs{a_\pm}\norm{t^2}\le1$, and, before the final normalisation, the
proof gives
\[
 g(z)=\frac{a_++a_-}{2\lambda^2}\,z^{2P}+\frac{a_+-a_-}{2\lambda}\,z^{P+1},
 \qquad
 g(S)\approx a_+J_+t^2J_+^*+a_-J_-t^2J_-^*,
\]
because $S^{2P}\approx\lambda^2(J_+t^2J_+^*+J_-t^2J_-^*)$ and
$S^{P+1}\approx\lambda(J_+t^2J_+^*-J_-t^2J_-^*)$: by Step~4 of the
proof, the errors of these two approximations are at most
$(4B+2)\lambda$ and $2B+2+\eta B\lambda$, respectively, in operator norm. These are
small compared with $\lambda^2$ and $\lambda$ when $\lambda$ is large
and, for the second one, $\eta$ is small. Thus the coefficient norm of
a polynomial controls its values at $S$ only through the powers of
degree at most $d$, as in Lemma~\ref{lem:low-power}; it gives no
information on the higher powers.

%% V13[4c]
\emph{Small reach constants.} Every number $\mu$ with the property
stated in part~(e) satisfies
\[
 \mu\le u^3\theta' ,
\]
where $u$ is the scale fixed in Step~2 of the proof. Indeed, $tK$ has
codimension one in $K$ and $e\notin tK$. Choose a unit vector
$f\perp tK$ and put $v=J_-e/\norm e$ and $w=J_+f$. These are unit
vectors with $\norm{\sqrt2J_-^*v}=\norm{\sqrt2J_+^*w}=\sqrt2$, so the
pair $(v,w)$ is admissible in~(e). Now $v=h_{0,0}/\norm e$, and
$S^kh_{0,0}$ is the chain vector of index $k$ in the numbering of
Step~5. The only chain vector which is not orthogonal to $w$ is
$h_{d,0}=u^3J_+e$, of index $dP$. Indeed, the chain vectors of the
first group and all gap vectors are orthogonal to $J_+K$, and for a
head vector of the row $d+j$ of the second group \eqref{eq:sep-rows}
gives, by induction on $j$,
\[
 J_+^*h_{d+j,i}=u^3\lambda^j\,t^{i+j}e\qquad(i+j<d),
\]
which belongs to $tK$, and so is orthogonal to $f$, unless $i=j=0$.
Hence, for every polynomial $g(z)=\sum_kg_kz^k$ of degree less than
$2dP$,
\[
 \ip{g(S)v}{w}=u^3g_{dP}\,\frac{\ip ef}{\norm e},\qquad
 \abs{\ip{g(S)v}{w}}\le u^3\abs{g_{dP}}\le u^3\one g .
\]
This proves the claim, because $\one g\le\theta'$ in~(e).
In the tower of Section~\ref{sec:tower}, the conditions of Step~2 give
$u\le\eta_{n+1}\le2^{-n-1}$ at the separation step from level $n$, and
$\theta_{n+1}\le1$; so the reach constants satisfy
$\mu_{n+1}\le2^{-3(n+1)}$, and they tend to zero. This does no harm.
Although the coefficient bounds $\theta_N$ tend to zero, the tests at
finer levels preserve a positive fraction of the pairing obtained at a
fixed earlier reach level, as shown in
Proposition~\ref{prop:universal-cyclicity}.

\section{The conversion step}\label{sec:conversion}

Let $(K,t,e)$ be a block and $q$ a polynomial. We embed $K$ as the head
of the first row of a grid in such a way that the row shift $S^c$ has
compression $q(t)$ to that head, differs little from $q(t)$ there,
and has a controlled norm on the whole grid.

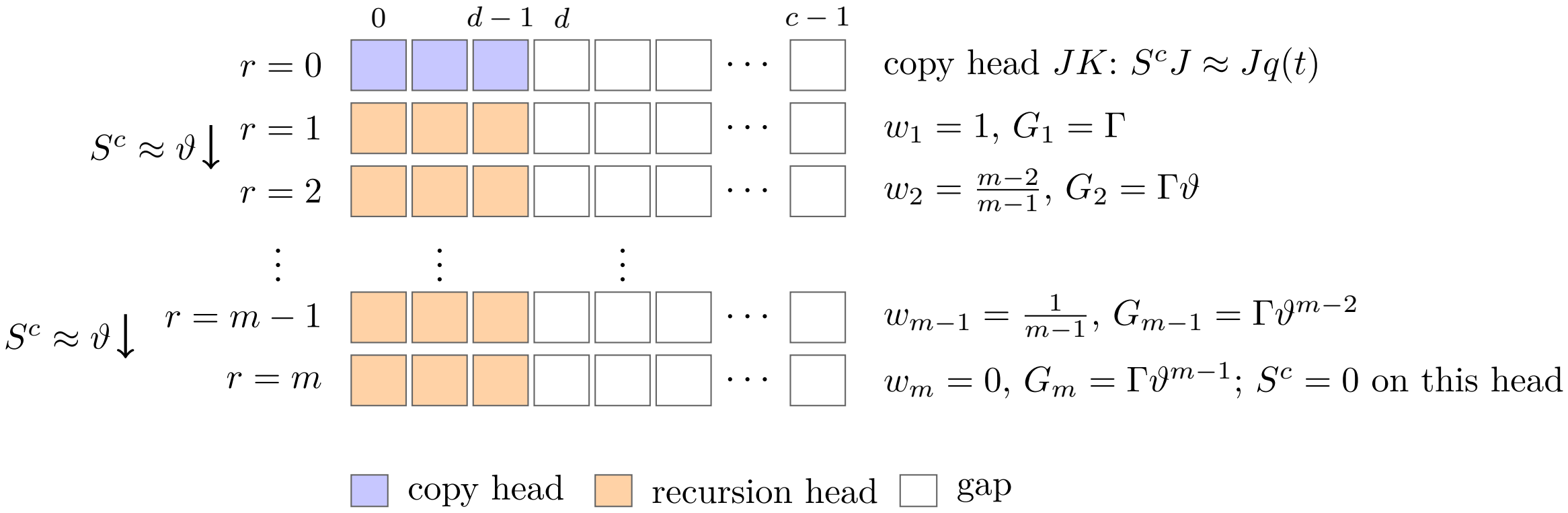
\begin{figure}[htbp]
\centering
\begin{tikzpicture}[x=0.6cm,y=0.62cm,
  cell/.style={draw=black!60,line width=0.4pt},
  copy/.style={cell,fill=blue!22},
  rec/.style={cell,fill=orange!35},
  gap/.style={cell,fill=white}]
\foreach \y/\lab/\k/\wlab in {0/0/copy/{copy head $JK$:\ $S^cJ\approx Jq(t)$},
   -1/1/rec/{$w_1=1$,\ $G_1=\Gamma$},
   -2/2/rec/{$w_2=\frac{m-2}{m-1}$,\ $G_2=\Gamma\vartheta$},
   -4/m-1/rec/{$w_{m-1}=\frac1{m-1}$,\ $G_{m-1}=\Gamma\vartheta^{m-2}$},
   -5/m/rec/{$w_m=0$,\ $G_m=\Gamma\vartheta^{m-1}$;\ $S^c=0$ on this head}}{
  \foreach \i in {0,1,2}{\draw[\k] (\i,\y) rectangle ++(0.9,0.8);}
  \foreach \i in {3,4,5}{\draw[gap] (\i,\y) rectangle ++(0.9,0.8);}
  \node at (6.55,\y+0.4) {$\cdots$};
  \draw[gap] (7.2,\y) rectangle ++(0.9,0.8);
  \node[anchor=east,font=\small] at (-0.25,\y+0.4) {$r=\lab$};
  \node[anchor=west,font=\small] at (8.5,\y+0.4) {\wlab};
}
\node at (1.45,-2.6) {$\vdots$}; \node at (4.45,-2.6) {$\vdots$};
\node at (-1.2,-2.6) {$\vdots$};
\node[font=\scriptsize] at (0.45,1.15) {$0$};
\node[font=\scriptsize] at (2.45,1.15) {$d-1$};
\node[font=\scriptsize] at (3.45,1.15) {$d$};
\node[font=\scriptsize] at (7.65,1.15) {$c-1$};
\foreach \xa/\ya/\yb in {-2.3/-0.55/-1.25,-3.7/-3.55/-4.25}{
  \draw[->,thick] (\xa,\ya) -- (\xa,\yb) node[midway,left,font=\small] {$S^c\approx\vartheta$};}
\draw[copy] (0,-6.6) rectangle ++(0.6,0.5); \node[anchor=west,font=\small] at (0.7,-6.35) {copy head};
\draw[rec] (4,-6.6) rectangle ++(0.6,0.5); \node[anchor=west,font=\small] at (4.7,-6.35) {recursion head};
\draw[gap] (9.0,-6.6) rectangle ++(0.6,0.5); \node[anchor=west,font=\small] at (9.7,-6.35) {gap};
\end{tikzpicture}
\caption{The conversion grid for $d=3$ (Proposition~\ref{prop:conversion}).
The head weights $w_r$ decrease linearly from $1$ to $0$. On the old head
$S^cJ\approx Jq(t)$. On each intermediate head $S^c$ approximates
$\vartheta$ times the isometry onto the next head (arrows). The gaps shift
isometrically to the next gap, and $S^c$ vanishes on the last row.}
\label{fig:conversion}
\end{figure}

First consider the untapered recursion
$h_{r,i}=\sum_jq_jh_{r-1,i+j}+G_r\phi_{r,i}$ in the rows
$r=1,\ldots,m$, with head scales $G_r$ in geometric progression of
ratio $\vartheta$. On the heads of the rows $1\le r<m$, the row shift
satisfies $S^c\phi_{r,i}=\vartheta\phi_{r+1,i}$. On the last head the
recursion stops, and $S^c\phi_{m,i}=-G_m^{-1}\sum_jq_jh_{m,i+j}$ is a
remainder which need not be small. For instance, when $q=1$ it equals
$-h_{m,i}/G_m$, which has norm at least one, since $h_{m,i}$ has the
component $G_m\phi_{m,i}$ in row $m$. We therefore multiply the
coefficients in row $r$ by a weight $w_r$ which decreases linearly
from $1$ to $0$, so that the remainder on the last head vanishes. The
error on each intermediate head is then $O(m^{-1})$. The heads are
mutually orthogonal domains, so the error on their sum is
$O(m^{-1/2})$. The grid is shown in Figure~\ref{fig:conversion}.

\begin{proposition}[Polynomial conversion]\label{prop:conversion}
Let $(K,t,e)$ be a block of dimension $d\ge1$, let $q$ be a polynomial,
%% REV[16]
and let $\vartheta>\max\{1,\abs{q(0)}\}$ and $0<\tau,\eta\le1$. Put
$\rho=(1+\tau)^{1/d}$ and $\ell=\max\{1,\deg q\}$. There are integers
$m\ge2$, $c>d+\ell$, a Hilbert space $E$ of dimension $(m+1)c$, an isometry
$J\colon K\to E$, a block $(E,S,Je)$ and an operator $D$ on $E$ with
the following properties.
\begin{enumerate}[label=\textup{(\alph*)}]
\item \emph{Comparison.} $JK$ reduces $D$, and $DJ=Jt$. On
 $(JK)^\perp$, $D$ is an orthogonal sum of $m$ truncated shifts of
 weight $1$ and length $d$ and of $m+1$ truncated shifts of weight
 $\rho$ and length $c-d$.
\item \emph{Low powers.} $\norm{S-D}\le\eta$, and the estimates
 \eqref{eq:low-diff}--\eqref{eq:low-comp} hold for every polynomial
 $p$ of degree at most $d$, with the single copy head $JK$.
\item \emph{The row shift on the old block.} $J^*S^cJ=q(t)$ and
 \[
  \norm{S^cJ-Jq(t)}\le\eta,\qquad \norm{(S^*)^cJ-Jq(t)^*}\le\eta .
 \]
\item \emph{The norm of the row shift.}
 $\norm{S^c}\le\max\{\norm{q(t)},\vartheta\}+\eta$.
\end{enumerate}
\end{proposition}

\begin{proof}
\emph{The grid.} We use the scheme of Section~\ref{subsec:grid} with $m+1$ rows of length
$c>d+\ell$. Row $0$ has a copy head with isometry $J$ and scale $1$. The
rows $r=1,\ldots,m$ have recursion heads of length $d$, with
\[
 a_r(z)=w_rq(z),\qquad w_r=\frac{m-r}{m-1},\qquad
 \Gamma_r=G_r:=\Gamma\vartheta^{r-1}.
\]
All gap scales are equal to $\gamma$. Thus
\begin{equation}\label{eq:taper-row}
 h_{0,i}=Jt^ie,\qquad
 h_{r,i}=w_r\sum_{j=0}^{\ell}q_j\,h_{r-1,i+j}+G_r\phi_{r,i}
 \quad(1\le r\le m),\qquad(0\le i<d),
\end{equation}
and $h_{r,i}=\gamma\rho^i\phi_{r,i}$ for $d\le i<c$. Note that
$w_1=1$ and $w_m=0$. Part~(a) holds by the definition of $D$.

\emph{The size of the rows.} Put $d'=d+\ell$ and let $F$ be the truncated shift of weight
$1$ on $\CC^{d'}$, with basis $e'_0,\ldots,e'_{d'-1}$, and $\Pi_d$ the
projection onto the span of $e'_0,\ldots,e'_{d-1}$. Then
\begin{equation}\label{eq:qF}
 \norm{q(F)}\le\dnorm q .
\end{equation}
Indeed, the matrix of $q(F)$ is the upper left $d'\times d'$ corner
of the lower triangular Toeplitz matrix $(q_{k-i})_{k,i\ge0}$, where
$q_k=0$ for $k<0$ and for $k>\deg q$. This Toeplitz matrix represents
multiplication by $q$ on the Hardy space $H^2$ in the basis
$1,z,z^2,\ldots$.
%% REV[17]
The span of $1,z,\ldots,z^{d'-1}$ is the orthogonal complement of the
shift-invariant subspace $z^{d'}H^2$, so the compression of the shift
to it is $F$ and the compression of the multiplication by $q$ is
$q(F)$; hence $\norm{q(F)}\le\max_{z\in\TT}\abs{q(z)}=\dnorm q$,
by the maximum modulus principle. For $0\le r\le m$ define
$\Upsilon_r\colon\CC^{d'}\to E$ by $\Upsilon_re'_i=h_{r,i}$. Since $i+j<d'$ for $i<d$
and $j\le \ell$, \eqref{eq:taper-row} says that
\[
 \Upsilon_r=w_r\Upsilon_{r-1}q(F)\Pi_d+\Delta_r\qquad(1\le r\le m),
\]
where $\Delta_r$ maps $e'_i$ to $G_r\phi_{r,i}$ for $i<d$ and to
$\gamma\rho^i\phi_{r,i}$ for $d\le i<d'$. We assume from now on
that
\begin{equation}\label{eq:eps-small}
 \gamma\rho^{d'}\le\Gamma\le1 .
\end{equation}
Then $\norm{\Delta_r}\le G_r$, since $G_r\ge G_1=\Gamma$ (recall that
$\vartheta>1$). For a unit vector $x=\sum_{i<d'} x_i e'_i$,
the head component of $\Upsilon_0x$ has norm at most
$\sum_{i<d}\abs{x_i}\norm{t^ie}\le\kappa'$. Its orthogonal gap component
has norm at most $\gamma\rho^{d'}\le1$, since the gap coordinates are
orthonormal. Thus $\norm{\Upsilon_0}\le\sqrt{(\kappa')^2+1}\le\kappa'+1$.

%% REV[19]
Put $M=\dnorm q$ and $L=q(F)\Pi_d$, so that
$\Upsilon_r=w_r\Upsilon_{r-1}L+\Delta_r$. In the basis
$e'_0,\ldots,e'_{d'-1}$ the matrix of $L$ is lower triangular, with
$q(0)$ on the first $d$ diagonal entries and zero on the others; hence
the spectral radius of $L$ is $\abs{q(0)}<\vartheta$. Fix a number $b$
with $\abs{q(0)}<b<\vartheta$. By the spectral radius formula there is
a constant $C_b\ge1$, depending only on $q$, $d'$ and $b$, such that
$\norm{L^k}\le C_bb^k$ for all $k\ge0$. Iterating the recursion gives
\[
 \Upsilon_r=w_r\cdots w_1\,\Upsilon_0L^r
 +\sum_{j=1}^{r}w_r\cdots w_{j+1}\,\Delta_jL^{r-j}
 \qquad(1\le r\le m),
\]
and therefore, since $0\le w_j\le1$ and $\norm{\Delta_j}\le G_j$,
\[
 \norm{\Upsilon_r}\le C_bb^r(\kappa'+1)+C_b\sum_{j=1}^{r}G_jb^{r-j}.
\]
Dividing by $G_r=\Gamma\vartheta^{r-1}$, and using
$G_j/G_r=\vartheta^{-(r-j)}$ and $b<\vartheta$, we obtain
\begin{equation}\label{eq:K1}
 \frac{\norm{\Upsilon_r}}{G_r}\le K_1:=\frac{C_b\vartheta(\kappa'+1)}{\Gamma}
 +\frac{C_b}{1-b/\vartheta}\qquad(1\le r\le m).
\end{equation}
The constant $K_1$ does not depend on $m$, $\gamma$ or $c$. (If
$\dnorm q<\vartheta$, the bound $\norm{L^k}\le\dnorm q^k$ from
\eqref{eq:qF} can be used instead, and gives \eqref{eq:K1} with
$C_b=1$ and $b=\dnorm q$. The point of using the spectral radius of
$L$ rather than its norm is that $\vartheta$ may be chosen close to
$\max\{1,\abs{q(0)}\}$, whatever the size of $\dnorm q$; see
Proposition~\ref{prop:sharp}.)

\emph{The row shift.} Let $A$ be the operator on $E$ defined as
follows: $AJ=Jq(t)$; $A\phi_{r,i}=\phi_{r+1,i}$ on the gaps of the
rows $r<m$; $A\phi_{r,i}=\vartheta\phi_{r+1,i}$ on the heads of the
rows $1\le r<m$; and $A=0$ on the head and on the gap of row $m$. The
three non-zero parts of $A$ have mutually orthogonal domains, and
mutually orthogonal ranges, so
\begin{equation}\label{eq:A-norm}
 \norm A\le\max\{\norm{q(t)},\vartheta\},\qquad AJ=Jq(t),\qquad A^*J=Jq(t)^*.
\end{equation}
We compare $S^c$ with $A$ by Lemma~\ref{lem:coordinates}(b). On the
gaps, $S^c=A$. On the head of row $m$, \eqref{eq:row-rec-shift} gives
$S^c\phi_{m,i}=G_m^{-1}(h_{m+1,i}-w_m\sum_jq_jh_{m,i+j})=0=A\phi_{m,i}$,
since $h_{m+1,i}=0$ by the convention at the end of the grid and $w_m=0$. On the
head of a row $1\le r<m$, \eqref{eq:row-rec-shift} and
\eqref{eq:taper-row} for the row $r+1$ give
\[
 (S^c-A)\phi_{r,i}=\frac{w_{r+1}-w_r}{G_r}\sum_{j=0}^{\ell}q_jh_{r,i+j}
 =-\frac1{(m-1)G_r}\,\Upsilon_rq(F)e'_i\qquad(i<d).
\]
By \eqref{eq:qF} and \eqref{eq:K1}, the restriction of $S^c-A$ to
this head has norm at most $MK_1/(m-1)$.
%% REV[20]
These $m-1$ heads are mutually orthogonal: if $x=\sum_{r=1}^{m-1}x_r$
with $x_r$ in the head of row $r$, then by the Cauchy--Schwarz
inequality
\[
 \norm{(S^c-A)x}\le\frac{MK_1}{m-1}\sum_{r=1}^{m-1}\norm{x_r}
 \le\frac{MK_1}{\sqrt{m-1}}\,\norm x .
\]
(The images of different heads under $S^c-A$ are not orthogonal, which
is why only the factor $(m-1)^{-1/2}$ is gained.) Finally, on the head
of row 0,
$S^cJt^ie=h_{1,i}$, and by \eqref{eq:taper-row} with $w_1=1$ the
difference $h_{1,i}-Jq(t)t^ie$ consists of $\Gamma\phi_{1,i}$ and of
the gap vectors $q_jh_{0,i+j}$ with $i+j\ge d$. These vectors are
orthogonal to $JK$, which gives $J^*S^cJ=q(t)$, and their sum has norm
at most $\Gamma+\gamma\rho^{d'}\one q$. Altogether
\begin{equation}\label{eq:taper-error}
 \norm{S^c-A}\le\kappa\bigl(\Gamma+\gamma\rho^{d'}\one q\bigr)
 +\frac{MK_1}{\sqrt{m-1}} .
\end{equation}

\emph{The boundary sum.} In \eqref{eq:boundary-sum}, the copy head
contributes at most $\kappa\gamma\rho^d$. For the head of row
$r\ge1$, the vector is $g_{r,d}-w_r\sum_{j=0}^{\ell}q_jh_{r-1,d+j}$, a
combination of gap vectors in columns at most $d'$; so this head
contributes at most $\gamma\rho^{d'}(1+\one q)/G_r$. For the row
ends, $\norm{h_{r+1,0}}\le\norm{\Upsilon_{r+1}}\le K_1G_{r+1}\le K_1G_m$
by \eqref{eq:K1} and $G_1\le\cdots\le G_m$.
Hence
\begin{equation}\label{eq:taper-boundary}
 \beta\le\kappa\gamma\rho^d
 +\frac{\gamma\rho^{d'}(1+\one q)}{\Gamma(1-\vartheta^{-1})}
 +\frac{mK_1\Gamma\vartheta^{m-1}}{\gamma\rho^{c-1}} .
\end{equation}

\emph{The choice of the parameters.} Let $\Gamma=\min\{1,\eta/(4\kappa)\}$.
With $K_1$ given by \eqref{eq:K1}, let $m\ge2$ be an integer with
$MK_1/\sqrt{m-1}\le\eta/2$.
Put $\delta=\eta/(2dB^2)$ with $B$ as in
Lemma~\ref{lem:low-power}. Choose $\gamma>0$ so small that
\eqref{eq:eps-small} holds, that $\kappa\gamma\rho^{d'}\one q\le\eta/4$,
and that the sum of the first two terms of \eqref{eq:taper-boundary}
is at most $\delta/2$. Since $\rho>1$, we can now choose an integer
$c>d+\ell$ so large that
\[
 \gamma\rho^{c-1}\ge \frac{2mK_1\Gamma\vartheta^{m-1}}{\delta}.
\]
Then \eqref{eq:taper-boundary} gives
$\beta\le\delta$. Thus
\eqref{eq:rank} and Lemma~\ref{lem:low-power} give (b), while
\eqref{eq:taper-error} gives $\norm{S^c-A}\le\eta$. Together with
\eqref{eq:A-norm} this gives (d) and the forward bound in (c). Since $JK$
reduces $A$, we have $A^*J=Jq(t)^*$, so the adjoint bound in (c) follows
from $\norm{(S^c-A)^*J}\le\eta$.
\end{proof}

%% REV[22]
On an intermediate head, $A$ is $\vartheta$ times an isometry, so the
estimate $\norm{S^c-A}\le\eta$ gives $\norm{S^c}\ge\vartheta-\eta$ for
the grids constructed above. Thus the bound in part~(d) cannot be
improved by more than $2\eta$, and the size of $\vartheta$ matters. Had
we estimated $\norm{L^k}$ by $\dnorm q^k$ in the proof, we would have
needed $\vartheta>\dnorm q$, and then
$\norm{S^c}>\dnorm q-\eta$. When
$\dnorm q>\max\{1,\norm{q(t)}\}$, for instance for
$q(z)=2z$ and $\norm t<\frac12$, this exceeds the optimal value
$\max\{1,\norm{q(t)}\}$ for small $\eta$. Under the hypothesis
$\vartheta>\max\{1,\abs{q(0)}\}$ of
Proposition~\ref{prop:conversion} the optimal value can be attained up
to $\eta$. This is the form of the conversion step which is used in
the proof of Theorem~A.

\begin{proposition}[Sharp conversion]\label{prop:sharp}
Let $(K,t,e)$ be a block of dimension $d\ge1$, let $q$ be a complex
polynomial, and let $0<\tau,\eta\le1$. Put $\rho=(1+\tau)^{1/d}$ and
$\ell=\max\{1,\deg q\}$. There are integers $m\ge2$ and $c>d+\ell$, a
Hilbert space $E$ of dimension $(m+1)c$, an isometry $J\colon K\to E$,
a block $(E,S,Je)$ and an operator $D$ on $E$, all arising from a
conversion grid as in the proof of
Proposition~\textup{\ref{prop:conversion}}, which satisfy parts
\textup{(a)--(c)} of Proposition~\textup{\ref{prop:conversion}} and
\begin{equation}\label{eq:sharp-conversion}
 \max\{1,\norm{q(t)}\}\le\norm{S^c}\le\max\{1,\norm{q(t)}\}+\eta .
\end{equation}
The lower bound in \eqref{eq:sharp-conversion} holds for every
conversion grid as in the proof of
Proposition~\textup{\ref{prop:conversion}}, so $\max\{1,\norm{q(t)}\}$
is the infimum of the possible row-shift norms in this construction.
\end{proposition}

\begin{proof}
%% REV[23]
\emph{The upper bound.} Since $t$ is nilpotent, the
spectrum of $q(t)$ is $\{q(0)\}$, and so $\abs{q(0)}\le\norm{q(t)}$.
Apply Proposition~\ref{prop:conversion} with
$\vartheta=\max\{1,\abs{q(0)}\}+\eta/2$, which satisfies its
hypothesis, and with the tolerance $\eta/2$ in place of $\eta$.
Parts~(a)--(c) then hold with tolerance $\eta/2\le\eta$, and
part~(d) gives
\[
 \norm{S^c}\le\max\bigl\{\norm{q(t)},\max\{1,\abs{q(0)}\}+\eta/2\bigr\}+\eta/2
 \le\max\{1,\norm{q(t)}\}+\eta .
\]

\emph{The lower bound.} For every conversion grid as in the
proof of Proposition~\ref{prop:conversion}, the exact compression
$J^*S^cJ=q(t)$ gives $\norm{S^c}\ge\norm{q(t)}$. Moreover $S^c$ acts
isometrically from the gap of row $0$ onto the gap of row $1$, and
these gaps have length $c-d>0$; so $\norm{S^c}\ge1$.
\end{proof}

\begin{remark}\label{rem:theta-one}
%% REV[24]
This remark is not used in the sequel. When $\abs{q(0)}<1$ one may
even take $\vartheta=1$ in Proposition~\ref{prop:conversion}. Choose
$\abs{q(0)}<b<1$ in its proof. Then \eqref{eq:K1} holds with
$\vartheta=1$, the bound $\norm A\le\max\{\norm{q(t)},1\}$ still
holds, $G_r=\Gamma$ for every $r$, and the sum of the $m$
recursion-head contributions to the boundary sum is bounded by
$m\gamma\rho^{d'}(1+\one q)/\Gamma$, which can be made arbitrarily
small after $m$ has been fixed. For example, this applies to
$q(z)=2z$ with $\vartheta=1$, although $\dnorm q=2$.
\end{remark}

\section{The tower and its limit}\label{sec:tower}

\subsection{Tests}

Polynomial tests divisible by $z^2$ are the objects which the
separation steps manipulate. For a block $(K,t,e)$ of dimension $d$ and
$\theta\in(0,1]$ let
\[
 \mathcal T_\theta(K,t)=\bigl\{p\in z^2\CC[z]:\deg p<d,\ \one p\le\theta,\
 \norm{p(t)}\le1\bigr\};
\]
this set contains the zero polynomial. Part~(d) of
Proposition~\ref{prop:sep-step} says that two tests on the two copies
can be imitated by one test for the new block, of smaller coefficient
norm. A conversion step preserves tests in the following weaker sense.

\begin{lemma}[Tests across a conversion step]\label{lem:conv-split}
Let $(K,t,e)$ be a block of dimension $d$, let $0<\tau,\eta\le1$ and
$\theta\in(0,1]$, and let the isometry $J\colon K\to E$ and the block
$(E,S,Je)$ be given by Proposition~\textup{\ref{prop:conversion}} or by
Proposition~\textup{\ref{prop:sharp}}, with these $\tau$ and $\eta$.
For all $p_+,p_-\in\mathcal T_\theta(K,t)$ there is
$g\in\mathcal T_\theta(E,S)$ with
\[
 \bigl\lVert g(S)-\tfrac12J\bigl(p_+(t)+p_-(t)\bigr)J^*\bigr\rVert
 \le2(1+\tau+\eta)\theta\le6\theta .
\]
\end{lemma}

\begin{proof}
Let $p=(p_++p_-)/2$; then $z^2\mid p$, $\one p\le\theta$,
$\norm{p(t)}\le1$ and $\deg p<d<\dim E$. By \eqref{eq:low-comp}, applied
with the single copy head $JK$,
$\norm{p(S)-Jp(t)J^*}\le(1+\tau+\eta)\theta$. Put
$g=p/\max\{1,\norm{p(S)}\}$. Then $g\in\mathcal T_\theta(E,S)$ and
since $Jp(t)J^*$ is a contraction,
\[
 \norm{g(S)-p(S)}=\max\{\norm{p(S)}-1,0\}
 \le\norm{p(S)-Jp(t)J^*}\le(1+\tau+\eta)\theta.
\]
The triangle inequality gives the assertion.
\end{proof}

The estimate uses only \eqref{eq:low-comp}, and is independent of the
target and of the head scales.
%% REV[25]
Unlike the error in Proposition~\ref{prop:sep-step}(d), the bound
$6\theta$ does not become small with the tolerance $\eta$: outside the
copy head, $p(S)$ is close to $p(D)$, which may be of size
$(1+\tau)\one p$ on the recursion heads and on the gaps, whereas
$Jp(t)J^*$ vanishes there. The error is small only because $\theta$ is
small. For this reason each conversion step of the tower below is
preceded by a separation step which makes the coefficient bound of the
tests small; by the second comment after
Proposition~\ref{prop:sep-step}, this reduction costs nothing in
operator norm.

\subsection{The construction}\label{sec:schedule}

Fix a non-increasing sequence $(\tau_n)_{n\ge0}$ in $(0,1]$ and a polynomial
$q_n$ for each $n\equiv2\pmod3$. We construct blocks
$(K_n,T_n,e_n)$ of dimensions $d_n$ and numbers $\theta_n\in(0,1]$,
starting from
\[
 (K_0,T_0,e_0)=(\CC,0,1),\qquad d_0=1,\qquad\theta_0=1 .
\]
The step from level $n$ to level $n+1$ produces, besides the new
block, an isometry $V_n\colon K_n\to K_{n+1}$, an operator $D_{n+1}$ on
$K_{n+1}$, two operators $W_n^\pm\colon K_{n+1}\to K_n$, a tolerance
$\eta_{n+1}\in(0,2^{-n-1}]$, a number $\nu_{n+1}>0$ and, if
$n\equiv0\pmod3$, a number $\mu_{n+1}>0$. Thus the tolerances are indexed by $j\ge1$, with $0<\eta_j\le2^{-j}$.
We write
$\mathcal T_n=\mathcal T_{\theta_n}(K_n,T_n)$. Before the step, the number
\[
 \bar\mu_n=\min\bigl(\{1\}\cup\{\mu_{n_0+1}:0\le n_0<n,\ n_0\equiv0\!\!\pmod3\}\bigr)
\]
is known. Each cycle has three steps. The first separation step records
a new reach constant. The second separation step makes the coefficient
norm of the tests small enough to protect all the reach constants recorded
so far, including the new one. It also enlarges the block beyond the
degree of the next target. The conversion step then realises that
target, with test error at most six times the coefficient bound.

\emph{Separation steps: $n\equiv0$ or $1\pmod3$.} Apply
Proposition~\ref{prop:sep-step} to $(K_n,T_n,e_n)$ with $\tau=\tau_n$,
a dilation $\lambda=\lambda_n\ge2$ and a tolerance $\eta=\eta_{n+1}$,
and put
\begin{gather*}
 (K_{n+1},T_{n+1},e_{n+1})=(E,S,J_-e_n),\qquad D_{n+1}=D,\\
 V_n=\frac{J_-+J_+}{\sqrt2},\qquad W_n^\pm=\sqrt2\,J_\pm^*,\qquad
 \theta_{n+1}=\frac{2\theta_n}{\lambda_n}.
\end{gather*}
The choices are made in the following order.
\begin{enumerate}[label=\textup{(\roman*)}]
\item Put $B_n=\max\{1+\tau_n,\max_{0\le k<d_n}\norm{T_n^k}\}$ and let
 \[
  \nu_{n+1}=4\theta_n\bigl[(B_n+1)\varpi_n+\eta_{n+1}B_n\bigr],\qquad
  \varpi_n=\frac{3B_n+2}{\lambda_n}+\frac{\eta_{n+1}B_n}2,
 \]
 be the bound in part~(d) of Proposition~\ref{prop:sep-step} for
 $\theta=\theta_n$. It tends to $0$ if first $\lambda_n\to\infty$ and
 then $\eta_{n+1}\to0$. We choose $\lambda_n$ and then $\eta_{n+1}$ so
 that
 \begin{equation}\label{eq:budget}
  \nu_{n+1}\le2^{-n-3}\bar\mu_n,\qquad\text{and}\qquad
  6\theta_{n+1}\le2^{-n-4}\bar\mu_n\quad\text{if }n\equiv1\!\!\pmod3 .
 \end{equation}
 This fixes $\theta_{n+1}$ and $\nu_{n+1}$; none of these choices
 involves the row length $P$.
%% REV[26]
 Note that $\theta_{n+1}=2\theta_n/\lambda_n\le\theta_n\le1$ because
 $\lambda_n\ge2$, so that $\mathcal T_{n+1}$ is defined.
\item We choose the row length $P\ge P_0$, where $P_0$ is given by
 Proposition~\ref{prop:sep-step}: $P=P_0$ if $n\equiv0\pmod3$, and $P$
 so large that $d_{n+1}=2d_nP>\deg q_{n+1}$ if $n\equiv1\pmod3$ (the
 next target is already prescribed). This fixes the new block.
\item If $n\equiv0\pmod3$, we let $\mu_{n+1}$ be the number $\mu$ of
 Proposition~\ref{prop:sep-step}(e) for $\theta'=\theta_{n+1}$; it
 depends on the new block. If $n\equiv1\pmod3$, this step records no
 new reach constant.
\end{enumerate}

\emph{Conversion steps: $n\equiv2\pmod3$.} Apply
Proposition~\ref{prop:sharp} to the block $(K_n,T_n,e_n)$, the target
$q_n$, the gap-growth parameter $\tau=\tau_n$ and the tolerance
$\eta=\eta_{n+1}$. This gives parts~(a)--(c) of
Proposition~\ref{prop:conversion} with that tolerance, and
$\norm{S^c}\le\max\{1,\norm{q_n(T_n)}\}+\eta_{n+1}$. Put
\begin{gather*}
 (K_{n+1},T_{n+1},e_{n+1})=(E,S,Je_n),\qquad D_{n+1}=D,\qquad V_n=J,\\
 W_n^+=W_n^-=J^*,\qquad\theta_{n+1}=\theta_n,\qquad
 \nu_{n+1}=6\theta_n .
\end{gather*}
We write $c_n$ for the length $c$ of the rows. Since
$\bar\mu_n=\bar\mu_{n-1}$ when $n\equiv2\pmod3$, the second condition
in \eqref{eq:budget}, imposed at the preceding step, gives
$\nu_{n+1}\le2^{-n-3}\bar\mu_n$ here as well.

At each step $\eta_{n+1}$ may be chosen below any prescribed positive
bound, subject to \eqref{eq:budget} at separation steps.
A sequence of blocks obtained in this way, together with the
accompanying data, is called a \emph{tower}.
%% REV[27]
By the choice of $P$ in (ii) at the preceding step, $\deg q_n<d_n$ at
every conversion level $n$.

\emph{The order of the choices.} Table~\ref{tab:order} lists the
parameters of one cycle in the order in which they are fixed, together
with the quantities on which each of them depends. The construction is
free of circularity for the following reason. The reach constant
$\mu_{n+1}$ is defined after the block $(K_{n+1},T_{n+1},e_{n+1})$ and
the number $\theta_{n+1}$ have been fixed, and nothing chosen up to
that point depends on it. It enters only later, through $\bar\mu_j$
for $j\ge n+1$, in the conditions \eqref{eq:budget} on $\lambda_j$ and
$\eta_{j+1}$. No lower bound for $\mu_{n+1}$ is available, since it
comes from a compactness argument; this is why the conditions
\eqref{eq:budget} are stated relative to $\bar\mu_n$ and not in
absolute terms.

\begin{table}[!htb]
\centering\small
\begin{tabular}{@{}>{\raggedright\arraybackslash}p{0.035\textwidth}>{\raggedright\arraybackslash}p{0.25\textwidth}>{\raggedright\arraybackslash}p{0.35\textwidth}>{\raggedright\arraybackslash}p{0.26\textwidth}@{}}
\toprule
 & Quantity & Depends on & Where it is fixed\\
\midrule
\multicolumn{4}{@{}l}{\emph{Before the construction}}\\
0 & $(\tau_n)_{n\ge0}$, $(q_n)_{n\equiv2\,(3)}$ & free (in the proof of Theorem~A: on $\varepsilon$) & Subsection~\ref{sec:schedule}\\
\midrule
\multicolumn{4}{@{}l}{\emph{Separation step, $n\equiv0$ or $1\pmod3$. Given: $(K_n,T_n,e_n)$, $\theta_n$, $\bar\mu_n$}}\\
1 & $\lambda_n\ge2$ & $\theta_n$, $B_n$, $\bar\mu_n$ & item (i), by \eqref{eq:budget}\\
2 & $\eta_{n+1}$ & $\lambda_n$, $\theta_n$, $B_n$, $\bar\mu_n$, and the prescribed upper bound & item (i), by \eqref{eq:budget}\\
3 & $\theta_{n+1}$, $\nu_{n+1}$ & $\theta_n$, $\lambda_n$, $\eta_{n+1}$, $B_n$ & item (i)\\
4 & $u$ & $d_n$, $\tau_n$, $\lambda_n$, $\eta_{n+1}$, $B_n$, and the constants $\kappa$, $\kappa'$ of the block & Proposition~\ref{prop:sep-step}, Step~2\\
5 & $P_0$ & $u$, $d_n$, $\tau_n$, $\lambda_n$, $\kappa'$ & Proposition~\ref{prop:sep-step}, Step~2\\
6 & $P$; then $(K_{n+1},T_{n+1},e_{n+1})$ and $d_{n+1}=2d_nP$ & $P_0$, and $\deg q_{n+1}$ if $n\equiv1$ & item (ii)\\
7 & $\mu_{n+1}$ (only if $n\equiv0$) & the new block and $\theta_{n+1}$ (by compactness, no lower estimate) & item (iii); Proposition~\ref{prop:sep-step}, Step~5\\
\midrule
\multicolumn{4}{@{}l}{\emph{Conversion step, $n\equiv2\pmod3$. Given: $(K_n,T_n,e_n)$, $\theta_n$, the target $q_n$}}\\
8 & $\eta_{n+1}$ & only the prescribed upper bound & Subsection~\ref{sec:schedule}\\
9 & $\vartheta=\max\{1,\abs{q_n(0)}\}+\eta_{n+1}/2$ & $q_n$, $\eta_{n+1}$ & proof of Proposition~\ref{prop:sharp}\\
10 & $b$, $C_b$ & $q_n$, $d_n+\ell$, $\vartheta$ & proof of Proposition~\ref{prop:conversion}\\
11 & $\Gamma$, then $K_1$ & $\eta_{n+1}$, $\kappa$; then $C_b$, $b$, $\vartheta$, $\kappa'$, $\Gamma$ & ibid.\\
12 & $m$ & $\dnorm{q_n}$, $K_1$, $\eta_{n+1}$ & ibid.\\
13 & $\gamma$ & $\Gamma$, $\tau_n$, $d_n$, $q_n$, $\eta_{n+1}$, $B_n$, $\kappa$ & ibid.\\
14 & $c_n$; then $(K_{n+1},T_{n+1},e_{n+1})$ and $d_{n+1}=(m+1)c_n$ & $\gamma$, $m$, $K_1$, $\Gamma$, $\vartheta$, $\eta_{n+1}$, $B_n$ & ibid.\\
15 & $\theta_{n+1}=\theta_n$, $\nu_{n+1}=6\theta_n$ & $\theta_n$ & Subsection~\ref{sec:schedule}\\
\bottomrule
\end{tabular}
\caption{The order of the choices in one cycle of the tower. Each
quantity depends only on the data of the current level and on
quantities listed above it. The reach constants enter only through
$\bar\mu_n$, which involves reach constants recorded at earlier
steps.}
\label{tab:order}
\end{table}

\begin{lemma}[Properties of the steps]\label{lem:steps}
In a tower, the following holds for every $n\ge0$. Let
$\rho_n=(1+\tau_n)^{1/d_n}$.
\begin{enumerate}[label=\textup{(T\arabic*)},leftmargin=3.2em]
\item $V_n$ is an isometry, its range reduces $D_{n+1}$, and
 $D_{n+1}V_n=V_nT_n$.
 On $K_{n+1}\ominus V_nK_n$, $D_{n+1}$ is an orthogonal sum of truncated
 shifts of weight $1$ or $\rho_n$ and, at a separation step, of one
 further operator unitarily equivalent to $T_n$. At a conversion step
 these summands include $m\ge2$ truncated shifts of weight $1$ and
 length $d_n$.
\item For every polynomial $p$ of degree at most $d_n$,
 $\norm{p(T_{n+1})-p(D_{n+1})}\le\eta_{n+1}\one p$. Consequently
 \begin{gather}
  \max\bigl\{\norm{p(T_{n+1})V_n-V_np(T_n)},
       \norm{p(T_{n+1})^*V_n-V_np(T_n)^*}\bigr\}
       \le\eta_{n+1}\one p,\label{eq:rl-spill}\\
  \norm{p(T_{n+1})}\le\max\{\norm{p(T_n)},(1+\tau_n)\one p\}
  +\eta_{n+1}\one p .\label{eq:rl-norm}
 \end{gather}
\item $W_n^\pm V_n=I$, and
 \begin{equation} \label{eq:bessel-ineq}
 \frac12(\norm{W_n^+v}^2+\norm{W_n^-v}^2)\le\norm v^2 \qquad \text{for} \quad v\in K_{n+1}.
 \end{equation}
\item For all $p_+,p_-\in\mathcal T_n$ there is $g\in\mathcal T_{n+1}$ with
 \[
  \Bigl\lVert g(T_{n+1})-\tfrac12\sum_{\pm}(W_n^\pm)^*p_\pm(T_n)W_n^\pm
  \Bigr\rVert\le\nu_{n+1} .
 \]
 Moreover $\sum_{j\ge n_0+2}\nu_j\le\mu_{n_0+1}/4$ for every
 $n_0\equiv0\pmod3$.
\item If $n\equiv0\pmod3$ and $v,w\in K_{n+1}$ satisfy
 $\norm v,\norm w\le2$ and $\norm{W_n^-v},\norm{W_n^+w}\ge\frac12$,
 then there is $g\in\mathcal T_{n+1}$ with
 $\re\ip{g(T_{n+1})v}{w}\ge\mu_{n+1}$.
\item If $n\equiv2\pmod3$, then $c_n<d_{n+1}$ and
 \begin{gather*}
  \max\bigl\{\norm{T_{n+1}^{c_n}V_n-V_nq_n(T_n)},
       \norm{(T_{n+1}^*)^{c_n}V_n-V_nq_n(T_n)^*}\bigr\}\le\eta_{n+1},\\
  \norm{T_{n+1}^{c_n}}\le\max\{1,\norm{q_n(T_n)}\}+\eta_{n+1}.
 \end{gather*}
\end{enumerate}
Moreover $\norm{T_n}\le1+\tau_0+\sum_{j=1}^n\eta_j$ and
$d_{n+1}\ge2d_n$.
\end{lemma}

\begin{proof}
At a separation step put $\widetilde V_n=(J_+-J_-)/\sqrt2$.
The orthogonality of the two copies makes $V_n$ and $\widetilde V_n$
isometries with orthogonal ranges whose sum is $J_-K_n\oplus J_+K_n$.
Since each copy reduces $D_{n+1}$ and $D_{n+1}J_\pm=J_\pm T_n$, the same
intertwining identity and its adjoint counterpart hold for their sum and
difference:
\[
 D_{n+1}U=UT_n,\qquad D_{n+1}^*U=UT_n^*
 \quad(U=V_n,\widetilde V_n).
\]
This proves (T1) on the two copies. The remaining summands are those of
Proposition~\ref{prop:sep-step}(a) or, at a conversion step,
Proposition~\ref{prop:conversion}(a). In either case $V_nK_n$ reduces
$D_{n+1}$. Thus $p(D_{n+1})V_n=V_np(T_n)$ and
$p(D_{n+1})^*V_n=V_np(T_n)^*$. Applying the low-power norm estimate
to $p(T_{n+1})-p(D_{n+1})$ and its adjoint gives \eqref{eq:rl-spill}.
The bound \eqref{eq:rl-norm} is \eqref{eq:low-norm}.
Starting from $T_0=0$, apply \eqref{eq:rl-norm} with $p(z)=z$.
Since $\tau_n\le\tau_0$, induction gives
$\norm{T_n}\le1+\tau_0+\sum_{j=1}^n\eta_j$, with the sum empty for $n=0$.

(T3): at a separation step $W_n^\pm V_n=I$ because
$J_\pm^*J_\mp=0$, and the inequality is Bessel's inequality for the
two orthogonal copies; at a conversion step both are clear. (T4): at a
separation step
$\frac12\sum_\pm(W_n^\pm)^*p_\pm(T_n)W_n^\pm=\sum_\pm J_\pm p_\pm(T_n)J_\pm^*$, and the
assertion is Proposition~\ref{prop:sep-step}(d), with
$\one g\le2\theta_n/\lambda_n=\theta_{n+1}$. At a conversion step it
is Lemma~\ref{lem:conv-split}. By \eqref{eq:budget} and the remark on
conversion steps, $\nu_j\le2^{-j-2}\bar\mu_{j-1}\le2^{-j-2}\mu_{n_0+1}$
for $j\ge n_0+2$, since $n_0<j-1$. Summing gives
$\sum_{j\ge n_0+2}\nu_j\le2^{-n_0-3}\mu_{n_0+1}\le\mu_{n_0+1}/8<\mu_{n_0+1}/4$. (T5) is
Proposition~\ref{prop:sep-step}(e), and (T6) is
Proposition~\ref{prop:conversion}(c) together with
\eqref{eq:sharp-conversion}. The last sentence of (T1) is
Proposition~\ref{prop:conversion}(a). At a separation step $d_{n+1}=2d_nP$ with $P\ge d_n+2$.
At a conversion step $d_{n+1}=(m+1)c_n$ with $m\ge2$ and $c_n>d_n$.
Both give $d_{n+1}\ge2d_n$.
\end{proof}

\subsection{The limit operator}

%% REV[28]
In this subsection $m$ and $n$ denote levels of the tower ($m$ is not
the number of rows of a conversion grid).
For $m\ge n$ let $V_{m,n}=V_{m-1}\cdots V_n\colon K_n\to K_m$, with
$V_{n,n}=I$. Write $(b_j)_{j\ge1}$ for the standard orthonormal basis
of $\ell^2$. Choose a unitary $\iota_0$ from $K_0$ onto
$\spn\{b_1\}$. Given $\iota_n$, define $\iota_{n+1}$ on $V_nK_n$ by
$\iota_{n+1}V_nv=\iota_nv$. Extend it on $K_{n+1}\ominus V_nK_n$ by
any unitary onto $\spn\{b_{d_n+1},\ldots,b_{d_{n+1}}\}$.
This gives compatible isometries $\iota_n$ with
$\iota_nK_n=\spn\{b_1,\ldots,b_{d_n}\}$.
Let $P_n=\iota_n\iota_n^*$ denote the orthogonal projection onto
$\iota_nK_n$. Since $d_n\to\infty$, $\bigcup_n\iota_nK_n$ is the space $c_{00}$ of
finitely supported sequences, which is dense in $\ell^2$, and
$P_n\to I$ strongly.
We write
\[
 \tilde\eta_n=\sum_{j>n}\eta_j\le2^{-n}
\]
for the tails of the series of the tolerances.

\begin{proposition}[The limit operator and transfer]\label{prop:limit}
In every tower the following hold.
\begin{enumerate}[label=\textup{(\alph*)}]
\item The operators $\iota_nT_n\iota_n^*$ converge in the strong-$*$ topology to an
 operator $T$ on $\ell^2$, the \emph{limit operator} of the tower, and
 \[
  \norm T\le\sup_n\norm{T_n}\le1+\tau_0+\tilde\eta_0 .
 \]
\item For every $n$ and every polynomial $p$ of degree at most $d_n$,
 \begin{align}
  \max\bigl\{\norm{p(T)\iota_n-\iota_np(T_n)},
           \norm{p(T)^*\iota_n-\iota_np(T_n)^*}\bigr\}
     &\le\tilde\eta_n\one p,\label{eq:transfer}\\
  \norm{p(T)}&\le\max\{\norm{p(T_n)},(1+\tau_n)\one p\}+\tilde\eta_n\one p .
  \label{eq:transfer-norm}
 \end{align}
\end{enumerate}
\end{proposition}

\begin{proof}
Compatibility gives $\iota_mV_{m,n}=\iota_n$ for $m\ge n$. Put
$\widetilde T_m=\iota_mT_m\iota_m^*$.
%% REV[29]
For $\psi\in K_n$ and $m\ge n$,
\[
 (\widetilde T_{m+1}-\widetilde T_m)\iota_n\psi
 =\iota_{m+1}(T_{m+1}V_m-V_mT_m)V_{m,n}\psi .
\]
Indeed, $\iota_n\psi=\iota_mV_{m,n}\psi=\iota_{m+1}V_mV_{m,n}\psi$,
and $\iota_k^*\iota_k=I$ for every $k$, so that
\[
 \widetilde T_{m+1}\iota_n\psi=\iota_{m+1}T_{m+1}V_mV_{m,n}\psi,
 \qquad
 \widetilde T_m\iota_n\psi=\iota_mT_mV_{m,n}\psi
 =\iota_{m+1}V_mT_mV_{m,n}\psi .
\]
The identity for $(\widetilde T_{m+1}^*-\widetilde T_m^*)\iota_n\psi$ has
$T_{m+1}^*$ and $T_m^*$ on the right. By \eqref{eq:rl-spill} of
Lemma~\ref{lem:steps} with $p(z)=z$,
both differences have norm at most $\eta_{m+1}\norm\psi$.
Since $\sum_m\eta_{m+1}<\infty$, both sequences are strongly Cauchy on
the dense union $\bigcup_n\iota_nK_n$. Their uniform norm bound
$\sup_m\norm{T_m}$ gives strong limits on $\ell^2$, and taking
limits in $\ip{\widetilde T_m x}{y}=\ip{x}{\widetilde T_m^*y}$ shows
that these are $T$ and $T^*$ for the same $T$. This proves (a).

For $k\ge1$, the equality $\iota_m^*\iota_m=I$ gives
$\iota_mT_m^k\iota_m^*=\widetilde T_m^k$, and the corresponding equality
holds for the adjoints. Products of uniformly bounded strongly
convergent sequences converge strongly. For $k=0$ the embedded identity
is $P_m\to I$ strongly. Consequently
$\iota_mp(T_m)\iota_m^*\to p(T)$ in the strong-$*$ topology for every polynomial $p$.

%% REV[30a]
For (b), let $\deg p\le d_n$ and $m\ge n$. Since $d_j\ge d_n$ for
$j\ge n$, the estimates \eqref{eq:rl-spill} and \eqref{eq:rl-norm} are
available for $p$ at every level $j\ge n$. Writing
\[
 p(T_m)V_{m,n}-V_{m,n}p(T_n)
 =\sum_{j=n}^{m-1}V_{m,j+1}\bigl(p(T_{j+1})V_j-V_jp(T_j)\bigr)V_{j,n},
\]
and similarly for the adjoints, and using \eqref{eq:rl-spill}
at the levels $n,\ldots,m-1$, gives
\[
 \max\bigl\{\norm{p(T_m)V_{m,n}-V_{m,n}p(T_n)},
           \norm{p(T_m)^*V_{m,n}-V_{m,n}p(T_n)^*}\bigr\}
 \le(\tilde\eta_n-\tilde\eta_m)\one p .
\]
Iterating \eqref{eq:rl-norm}, in which $\tau_j\le\tau_n$ for $j\ge n$, gives
\[
 \norm{p(T_m)}\le\max\{\norm{p(T_n)},(1+\tau_n)\one p\}
                        +(\tilde\eta_n-\tilde\eta_m)\one p .
\]
Embed these estimates using $\iota_m V_{m,n}=\iota_n$ and pass to the
strong limits on each vector:
%% REV[30b]
for $\psi\in K_n$,
\[
 p(T)\iota_n\psi-\iota_np(T_n)\psi
 =\lim_{m\to\infty}\iota_m\bigl(p(T_m)V_{m,n}-V_{m,n}p(T_n)\bigr)\psi ,
\]
because $\iota_mp(T_m)\iota_m^*\iota_n\psi=\iota_mp(T_m)V_{m,n}\psi$
and $\iota_np(T_n)\psi=\iota_mV_{m,n}p(T_n)\psi$. The adjoints are
treated in the same way, and
$\norm{p(T)x}=\lim_m\norm{\iota_mp(T_m)\iota_m^*x}
\le\liminf_m\norm{p(T_m)}\norm x$ for $x\in\ell^2$.
This proves \eqref{eq:transfer} and
\eqref{eq:transfer-norm}.
\end{proof}

\subsection{Every non-zero vector is cyclic}

%% REV[31]
The proof of cyclicity pulls vectors of a fine level $K_N$ back to a
coarse level along all sequences of signs, and averages over these
sequences. The following lemma collects the two facts about this
averaging which are needed.

\begin{lemma}[Averaging over paths]\label{lem:paths}
Let $n_1\le N$ be levels of a tower. For a sequence of signs
$\omega=(\omega_{n_1},\ldots,\omega_{N-1})\in\{+,-\}^{N-n_1}$ put
\[
 W_\omega=W_{n_1}^{\omega_{n_1}}\cdots W_{N-1}^{\omega_{N-1}}
 \colon K_N\to K_{n_1}
\]
(the identity if $N=n_1$), and write $\EE$ for the average over the
$2^{N-n_1}$ sequences $\omega$.
\begin{enumerate}[label=\textup{(\alph*)}]
\item $W_\omega V_{N,n_1}=I$ for every $\omega$, and
 $\EE\norm{W_\omega z}^2\le\norm z^2$ for every $z\in K_N$.
\item For every family $(p_\omega)_\omega$ of tests in
 $\mathcal T_{n_1}$ there is a test $p\in\mathcal T_N$ with
 \[
  \Bigl\lVert p(T_N)-\EE\bigl[W_\omega^*\,p_\omega(T_{n_1})\,W_\omega\bigr]
  \Bigr\rVert\le\sum_{j=n_1+1}^{N}\nu_j .
 \]
\end{enumerate}
\end{lemma}

\begin{proof}
For operators $A_+,A_-$ on $K_n$ put
$\cC_n(A_+,A_-)=\frac12\sum_{\pm}(W_n^\pm)^*A_\pm W_n^\pm$, an operator
on $K_{n+1}$. Write $\cC_n(A_+,A_-)=Z_n^*(A_+\oplus A_-)Z_n$, where
$Z_n\colon K_{n+1}\to K_n\oplus K_n$ is given by
$Z_n v=(W_n^+v,W_n^-v)/\sqrt2$. By \eqref{eq:bessel-ineq},
$\norm{Z_n}\le1$. Thus
\begin{equation}\tag{$\ast$}\label{eq:C-contraction}
 \norm{\cC_n(A_+,A_-)-\cC_n(B_+,B_-)}
 \le \max\{\norm{A_+-B_+},\norm{A_--B_-}\}.
\end{equation}
We prove (a) and (b) by induction on $N\ge n_1$. For $N=n_1$ there is
only the empty sequence, $W_\omega=I$, and $p=p_\omega$ satisfies (b)
with error $0$.

Suppose that the lemma holds for $N$. A sequence of signs of length
$N+1-n_1$ is a pair $(\omega,\sigma)$, with $\omega$ as above and
$\sigma=\omega_N\in\{+,-\}$, and
$W_{(\omega,\sigma)}=W_\omega W_N^\sigma$.

(a) By (T3) of Lemma~\ref{lem:steps},
$W_{(\omega,\sigma)}V_{N+1,n_1}=W_\omega W_N^\sigma V_NV_{N,n_1}
=W_\omega V_{N,n_1}=I$. For $z\in K_{N+1}$, the induction hypothesis,
applied to the two vectors $W_N^\pm z\in K_N$, and then
\eqref{eq:bessel-ineq} give
\[
 \EE\norm{W_{(\omega,\sigma)}z}^2
 =\frac12\sum_{\sigma=\pm}\EE_\omega\norm{W_\omega W_N^\sigma z}^2
 \le\frac12\sum_{\sigma=\pm}\norm{W_N^\sigma z}^2\le\norm z^2 ,
\]
where $\EE_\omega$ is the average over the sequences $\omega$ of
length $N-n_1$.

(b) Let $(p_{(\omega,\sigma)})$ be a family of tests in
$\mathcal T_{n_1}$. For each sign $\sigma$ put
$C^\sigma=\EE_\omega\bigl[W_\omega^*\,p_{(\omega,\sigma)}(T_{n_1})\,W_\omega\bigr]$,
an operator on $K_N$. By the induction hypothesis there are
$p^+,p^-\in\mathcal T_N$ with
$\norm{p^\sigma(T_N)-C^\sigma}\le\sum_{j=n_1+1}^{N}\nu_j$. Since
$W_{(\omega,\sigma)}^*=(W_N^\sigma)^*W_\omega^*$,
\[
 \EE\bigl[W_{(\omega,\sigma)}^*\,p_{(\omega,\sigma)}(T_{n_1})\,W_{(\omega,\sigma)}\bigr]
 =\frac12\sum_{\sigma=\pm}(W_N^\sigma)^*C^\sigma W_N^\sigma
 =\cC_N(C^+,C^-).
\]
By (T4) at the level $N$ there is $p\in\mathcal T_{N+1}$ with
$\norm{p(T_{N+1})-\cC_N(p^+(T_N),p^-(T_N))}\le\nu_{N+1}$, and by
\eqref{eq:C-contraction}
\[
 \norm{\cC_N(p^+(T_N),p^-(T_N))-\cC_N(C^+,C^-)}
 \le\max_{\sigma=\pm}\norm{p^\sigma(T_N)-C^\sigma}
 \le\sum_{j=n_1+1}^{N}\nu_j .
\]
The triangle inequality gives (b) for $N+1$.
\end{proof}

\begin{proposition}[Universal cyclicity]\label{prop:universal-cyclicity}
For all unit vectors $x,y\in\ell^2$ there is a polynomial $p$ with
$\re\ip{p(T)x}{y}>0$. Consequently every non-zero vector of $\ell^2$ is
cyclic for $T$.
\end{proposition}

We first choose a separation level $n_0$ to fix a positive reach constant $\mu$.
Every path from a finer level $N$ back to $K_{n_0+1}$ sends each embedded
vector from $K_{n_0}$ to its copy under $V_{n_0}$. For the errors in
approximating $x$ and $y$ by such coarse vectors, \eqref{eq:bessel-ineq}
bounds their mean squares after pullback. Thus at least half the paths give
a pair to which (T5) applies. Combining the resulting tests
in pairs (Lemma~\ref{lem:paths}) gives a single polynomial at level $N$ whose positive pairing survives
as $N\to\infty$.

\begin{proof}
\emph{A coarse level.} Choose $n_0\equiv0\pmod3$ so large that
$\norm{(I-P_{n_0})x}$ and $\norm{(I-P_{n_0})y}$ are at most $\frac18$. Fix $\mu=\mu_{n_0+1}$ at this stage: the reach constants tend to zero
(third comment after Proposition~\ref{prop:sep-step}), and no lower
bound for them is available. Put $a=\iota_{n_0}^*x$ and
$a'=\iota_{n_0}^*y$; then $\frac78\le\norm a,\norm{a'}\le1$. For
$N\ge n_0+1$ let $v=\iota_N^*x$ and $w=\iota_N^*y$. Since
$\iota_N^*P_{n_0}x=V_{N,n_0}a$,
\[
 \norm{v-V_{N,n_0}a}\le\tfrac18,\qquad\norm{w-V_{N,n_0}a'}\le\tfrac18 .
\]

%% REV[33]
\emph{Random paths.} Let $\omega=(\omega_{n_0+1},\ldots,\omega_{N-1})$ be a sequence of
independent signs, each $\pm$ with probability $\frac12$, and let
\[
 W_\omega=W_{n_0+1}^{\omega_{n_0+1}}\cdots W_{N-1}^{\omega_{N-1}}
 \colon K_N\to K_{n_0+1}
\]
be as in Lemma~\ref{lem:paths} with $n_1=n_0+1$ (the identity if
$N=n_0+1$); thus $\PP$ and $\EE$ refer to the uniform distribution on
the $2^{N-n_0-1}$ sequences. By Lemma~\ref{lem:paths}(a),
$W_\omega V_{N,n_0}=W_\omega V_{N,n_0+1}V_{n_0}=V_{n_0}$ and
$\EE\norm{W_\omega z}^2\le\norm z^2$ for $z\in K_N$. Hence, by Chebyshev's inequality,
\[
 \PP\bigl\{\norm{W_\omega v-V_{n_0}a}\ge\tfrac14\bigr\}
 \le16\,\EE\norm{W_\omega(v-V_{N,n_0}a)}^2\le 16\norm{v-V_{N,n_0}a}^2 \le\tfrac14,
\]
and likewise for $w$ and $a'$. So with probability at least
$\frac12$ both $\norm{W_\omega v-V_{n_0}a}$ and
$\norm{W_\omega w-V_{n_0}a'}$ are less than $\frac14$; call such paths
\emph{good}. For a good path, $\norm{W_\omega v}$ and
$\norm{W_\omega w}$ are at most $\frac54$. Moreover
$\norm{W_{n_0}^\pm}\le\sqrt2$ by (T3), and $W_{n_0}^\pm V_{n_0}=I$, so
\[
 \norm{W_{n_0}^-W_\omega v}\ge\norm a-\sqrt2\cdot\tfrac14>\tfrac12,
 \qquad\norm{W_{n_0}^+W_\omega w}>\tfrac12 .
\]
%% REV[33b]
Here $W_{n_0}^-W_\omega v=a+W_{n_0}^-(W_\omega v-V_{n_0}a)$, and
$\norm a-\frac{\sqrt2}4\ge\frac78-\frac{\sqrt2}4>0.875-0.354>\frac12$;
the same computation applies to $w$ and $a'$.
By (T5) at the level $n_0$ there is $p_\omega\in\mathcal T_{n_0+1}$ with
$\re\ip{p_\omega(T_{n_0+1})W_\omega v}{W_\omega w}\ge\mu$. For the other
paths let $p_\omega=0$. The operator
$C=\EE\bigl[W_\omega^*\,p_\omega(T_{n_0+1})\,W_\omega\bigr]$ on $K_N$
satisfies $\re\ip{Cv}{w}\ge\mu/2$.
%% REV[34]
Indeed,
$\ip{Cv}{w}=\EE\,\ip{p_\omega(T_{n_0+1})W_\omega v}{W_\omega w}$; the
good paths have probability at least $\frac12$ and each of them
contributes at least $\mu$ to the real part, while the other paths
contribute $0$. Note that $C$ and the tests $p_\omega$ depend on $N$,
$x$ and $y$.

%% REV[35]
\emph{One polynomial for all paths.} By Lemma~\ref{lem:paths}(b) with
$n_1=n_0+1$, applied to the family $(p_\omega)$, there is
$p_N\in\mathcal T_N$ with
\[
 \norm{p_N(T_N)-C}\le\sum_{j=n_0+2}^N \nu_j\le\frac\mu4,
\]
by the last assertion of (T4); hence $\re\ip{p_N(T_N)v}{w}\ge\mu/4$,
since $\norm v,\norm w\le1$. (In terms of the binary tree of sign
sequences, with leaves at the level $n_0+1$: the operator $C$ is
obtained from the operators $p_\omega(T_{n_0+1})$ at the leaves by
applying the averaging maps $\cC_{n_0+1},\ldots,\cC_{N-1}$ of the proof
of Lemma~\ref{lem:paths}, and each application of $\cC_n$ is replaced
by the choice of one test, by (T4), at the cost $\nu_{n+1}$. The
error $\nu_{n_0+1}$ of the step which produced $K_{n_0+1}$ does not
occur.)

\emph{Passage to $T$.} Since $\deg p_N<d_N$ and $\one{p_N}\le1$,
\eqref{eq:transfer} and \eqref{eq:transfer-norm} give
$\norm{p_N(T)\iota_N-\iota_Np_N(T_N)}\le \tilde\eta_N$ and
$\norm{p_N(T)}\le\max\{1,2\}+1=3$
%% REV[36]
(recall that $\norm{p_N(T_N)}\le1$, $(1+\tau_N)\one{p_N}\le2$ and
$\tilde\eta_N\le1$). As $P_Nx=\iota_Nv$ and $P_Ny=\iota_Nw$,
\[
\begin{split}
    &\abs{\re\ip{p_N(T)x}{y} - \re\ip{p_N(T_N)v}{w}} \\
    &\le\abs{\ip{p_N(T)x}{y-P_Ny} + \ip{p_N(T)(x - P_Nx)}{P_Ny} + \ip{p_N(T)\iota_N v - \iota_Np_N(T_N) v}{P_Ny}} \\
    &\le 3\bigl(\norm{(I-P_N)y}+\norm{(I-P_N)x}\bigr) + \tilde\eta_N.
\end{split}
\]
Hence,
\[
 \re\ip{p_N(T)x}{y}\ge\frac\mu4-\tilde\eta_N
 -3\bigl(\norm{(I-P_N)x}+\norm{(I-P_N)y}\bigr).
\]
The number $\mu$ was fixed before $N$, and the right-hand side is
positive for large $N$. If some non-zero $x$ were not cyclic, the
closed subspace $\overline{\{p(T)x:p\in\CC[z]\}}$ would be proper.
A unit vector $y$ in its orthogonal complement would contradict the
positive pairing just proved for $x/\norm x$ and $y$.
\end{proof}

\subsection{Powers at the conversion levels}\label{subsec:conv-levels}

\begin{proposition}\label{prop:conv-level}
Let $n\equiv2\pmod3$ be a conversion level of a tower and put
$E_n=T^{c_n}-q_n(T)$. Then
\begin{align}
 \max\{\norm{E_n\iota_n},\norm{E_n^*\iota_n}\}
   &\le (1+\one{q_n})\tilde\eta_n,\label{eq:conv-level}\\
 \norm{T^{c_n}}
   &\le \max\bigl\{\norm{q_n(T)}+\tilde\eta_n\one{q_n},
                       1+\tau_{n+1}\bigr\}+\tilde\eta_n .
                       \label{eq:taper-limitnorm}
\end{align}
\end{proposition}

\begin{proof}
Since $c_n<d_{n+1}$ and $\deg q_n<d_n$, we may apply
\eqref{eq:transfer} to $z^{c_n}$ at level $n+1$ and to $q_n$ at
level $n$. Using $\iota_n=\iota_{n+1}V_n$, we obtain
\begin{align*}
 \norm{E_n\iota_n}
 &\le \norm{(T^{c_n}\iota_{n+1}-\iota_{n+1}T_{n+1}^{c_n})V_n}
       +\norm{T_{n+1}^{c_n}V_n-V_nq_n(T_n)}\\
 &\qquad+\norm{\iota_nq_n(T_n)-q_n(T)\iota_n}\\
 &\le \tilde\eta_{n+1}+\eta_{n+1}+\tilde\eta_n\one{q_n}.
\end{align*}
The middle bound is (T6). For $E_n^*\iota_n$, the adjoint estimates
in \eqref{eq:transfer} give the same first and third bounds, and (T6)
gives $\norm{(T_{n+1}^*)^{c_n}V_n-V_nq_n(T_n)^*}\le\eta_{n+1}$.
Since $\tilde\eta_n=\eta_{n+1}+\tilde\eta_{n+1}$, this proves
\eqref{eq:conv-level}.

By \eqref{eq:transfer-norm} at level $n+1$,
\[
 \norm{T^{c_n}}\le
 \max\{\norm{T_{n+1}^{c_n}},1+\tau_{n+1}\}+\tilde\eta_{n+1}.
\]
By (T6), $\norm{T_{n+1}^{c_n}}\le\max\{1,\norm{q_n(T_n)}\}+\eta_{n+1}$.
As $\iota_n$ is an isometry, \eqref{eq:transfer} at level $n$ gives
$\norm{q_n(T_n)}\le\norm{q_n(T)}+\tilde\eta_n\one{q_n}$.
Combining these bounds proves \eqref{eq:taper-limitnorm}.
\end{proof}

%% V13[5]
\emph{Explicit witnesses for the failure of polynomial boundedness.}
An operator $R$ is \emph{polynomially bounded} if there is a constant
$C$ such that $\norm{p(R)}\le C\dnorm p$ for every polynomial $p$. A
hypercyclic operator has unbounded orbits, so it is not power bounded
and, a fortiori, not polynomially bounded. For the limit operator $T$
of a tower the construction gives explicit monomials $p$, with
$\dnorm p=1$, for which $\norm{p(T)}$ is large, in two ways.

\emph{Constant targets.} Let $n$ be a conversion level whose target
$q_n$ is a constant polynomial. By
Proposition~\ref{prop:conversion}(c),
$V_n^*T_{n+1}^{c_n}V_n=q_n(T_n)=q_n(0)I$. Since $c_n<d_{n+1}$, the
estimate \eqref{eq:transfer} at level $n+1$ applies to the monomial
$z^{c_n}$, whose coefficient norm is one. Compressing it with
$\iota_n=\iota_{n+1}V_n$ gives
\[
 \norm{\iota_n^*T^{c_n}\iota_n-q_n(0)I}\le\tilde\eta_{n+1}\le2^{-n-1}.
\]
The basis vector $b_1$ of $\ell^2$ lies in $\iota_nK_n$ for every $n$.
Hence
\[
 \norm{T^{c_n}}\ge\abs{\ip{T^{c_n}b_1}{b_1}}\ge\abs{q_n(0)}-2^{-n-1}.
\]
In the tower used for Theorem~A each of the constants $1,2,3,\ldots$
occurs as a target, so these lower bounds are unbounded, and they are
witnessed on the single vector $b_1$.

\emph{Dyadic powers.} For every tower, whatever its targets,
\[
 \sup_{j\ge0}\norm{T^{2^j}}=\infty .
\]
To see this, let $n$ be a separation level, let $P$ be the row length
of this step, and write $d=d_n$, $\rho=\rho_n$ and $L=P-1-d\ge1$. The
unit vector $\phi_{0,d}$ is the first gap coordinate of row $0$, and
\eqref{eq:step-gap} gives
\[
 T_{n+1}^k\phi_{0,d}=\rho^k\phi_{0,d+k}\qquad(0\le k\le L).
\]
By the choice of $P$ in Step~2 of the proof of
Proposition~\ref{prop:sep-step},
$\rho^{P-1}\ge u^{-6}(1+\lambda_n)^d(\kappa'+1)\ge3^d$, while
$\rho^d=1+\tau_n\le2$; hence $\rho^L\ge3^d/2$. Let $j=j(n)$ be the
integer with $2^j\le L<2^{j+1}$. Then $k=2^j$ satisfies
$L/2<k\le L<d_{n+1}$, and \eqref{eq:transfer} at level $n+1$, applied
to $z^k$, yields
\[
 \norm{T^{2^j}}\ge\norm{T_{n+1}^{2^j}\phi_{0,d}}-\tilde\eta_{n+1}
 =\rho^{2^j}-\tilde\eta_{n+1}\ge\sqrt{3^{d_n}/2}-2^{-n-1}.
\]
The right-hand side tends to infinity along the separation levels,
because $d_n\to\infty$. Thus the monomials $z^{2^j}$, $j\ge0$, which
do not depend on any choice made in the construction, already show
that $T$ is not polynomially bounded.

\subsection{The spectrum of a tower}

Recall the approximate point spectrum $\sigma_{\mathrm{ap}}(T)$ and
the Fredholm essential spectrum $\sigma_{\mathrm{ess}}(T)$ from
Section~\ref{subsec:conventions}.

\begin{proposition}\label{prop:tower-spectrum}
For the limit operator $T$ of every tower,
\[
 \sigma_{\mathrm{ess}}(T)=\sigma_{\mathrm{ap}}(T)=\sigma(T)=\overline{\DD}.
\]
\end{proposition}

\begin{proof}
%% REV[37]
At level $n$ the polynomial $p(z)=z^{d_n}$ has degree exactly $d_n$,
so \eqref{eq:transfer-norm} applies. Since $T_n^{d_n}=0$ and $\one p=1$,
\[
 \norm{T^{d_n}}\le 1+\tau_n+\tilde\eta_n.
\]
The right-hand side is bounded, and $d_n\to\infty$ because
$d_{n+1}\ge2d_n$ (Lemma~\ref{lem:steps}). The spectral radius formula
gives $r(T)\le1$.

Fix $\zeta \in \mathbb{C}$ with $|\zeta| \le 1$. At each conversion level $n$, put $d=d_n$. By
(T1), $K_{n+1}\ominus V_nK_n$ contains a subspace, with orthonormal
basis $f_0,\ldots,f_{d-1}$, which reduces $D_{n+1}$ and on which
$D_{n+1}$ is the truncated shift of weight $1$: $D_{n+1}f_i=f_{i+1}$
for $i<d-1$ and $D_{n+1}f_{d-1}=0$. Put
\[
 v_n=\frac{\sum_{j=0}^{d-1}\zeta^j f_{d-1-j}}
              {(\sum_{j=0}^{d-1}\abs{\zeta}^{2j})^{1/2}},
\]
with the convention $0^0=1$, so that $v_n=f_{d-1}$ if $\zeta=0$.
Then
\[
 \norm{(D_{n+1}-\zeta I)v_n}
 =\frac{\abs{\zeta}^{d}}{(\sum_{j=0}^{d-1}\abs{\zeta}^{2j})^{1/2}}
 \longrightarrow0 .
\]
Indeed, $(D_{n+1}-\zeta I)v_n$ is $-\zeta^d f_0$ divided by the
denominator. As $d=d_n\to\infty$, the numerator tends to zero if
$\abs\zeta<1$, and the quotient is $1/\sqrt d$ if $\abs\zeta=1$. Put
$x_n=\iota_{n+1}v_n$.
By \eqref{eq:transfer} with $p(z)=z$ at level $n+1$ and by (T2),
\[
 \norm{(T-\zeta I)x_n}\le
 \tilde\eta_{n+1}+\eta_{n+1}+\norm{(D_{n+1}-\zeta I)v_n}
 \longrightarrow0 .
\]
The $x_n$ belong to the pairwise orthogonal subspaces
$\iota_{n+1}K_{n+1}\ominus\iota_nK_n$ ($n\equiv2\pmod3$), so they form
an orthonormal sequence. This gives $\zeta\in\sigma_{\mathrm{ap}}(T)$.
If $T-\zeta I$ were Fredholm, its kernel would be finite-dimensional,
and $\norm{(T-\zeta I)x}\ge \delta_0\norm{x-Qx}$ for some $\delta_0>0$ and all
$x$, where $Q$ is the orthogonal projection onto the kernel. If
$g_1,\ldots,g_k$ is an orthonormal basis of the kernel, Bessel's
inequality gives $\sum_n\abs{\ip{x_n}{g_i}}^2<\infty$ for each $i$, so
$\norm{Qx_n}\to0$ and $\norm{(T-\zeta I)x_n}\ge \delta_0(1-\norm{Qx_n})\to\delta_0$,
contradicting the last display. Hence
$\zeta\in\sigma_{\mathrm{ess}}(T)$ as well. Both sets lie in
$\sigma(T)$, and $r(T)\le1$ gives the reverse inclusion.
\end{proof}

\subsection{Completion of the construction}

\begin{proof}[Proof of Theorem~A]
%% REV[38]
Fix $\varepsilon>0$ and put $\alpha=\min\{1,\varepsilon/3\}$.
Choose the targets $(q_n)_{n\equiv2\,(3)}$ so that every polynomial
in $(\QQ+i\QQ)[z]$ occurs infinitely often. Build the tower of
Subsection~\ref{sec:schedule} with $\tau_n=\alpha/(n+1)$ and
$0<\eta_{n+1}\le\alpha2^{-n-1}$, subject to \eqref{eq:budget} at the
separation steps. Proposition~\ref{prop:limit} gives
\[
 \norm T\le 1+\tau_0+\sum_{j=1}^\infty\eta_j\le 1+2\alpha<1+\varepsilon .
\]

Proposition~\ref{prop:tower-spectrum} gives
$\sigma_{\mathrm{ess}}(T)=\sigma(T)=\overline{\DD}$. Fix
$A\in\mathcal A(T)$. For each integer $j\ge1$ choose a polynomial
$r_j\in(\QQ+i\QQ)[z]$ with $\norm{r_j(T)-A}<1/j$. This is possible by the definition of
$\mathcal A(T)$ and by approximating the finitely many coefficients
of each polynomial by Gaussian rationals. Each $r_j$ occurs at
arbitrarily late conversion levels, so we can choose $n_j$ strictly
increasing with
\[
 q_{n_j}=r_j,\qquad (1+\one{r_j})2^{-n_j}\le 1/j.
\]
Set $k_j=c_{n_j}$. These are strictly increasing positive integers,
since $d_n<c_n<d_{n+1}$ at every conversion level and the dimensions
increase. As $\tilde\eta_n\le2^{-n}$ and $\tau_n\to0$,
\eqref{eq:taper-limitnorm} of Proposition~\ref{prop:conv-level} gives
\begin{equation}\label{eq:optimal-limsup}
 \limsup_{j\to\infty}\norm{T^{k_j}}\le\max\{1,\norm A\}.
\end{equation}

For $x\in\bigcup_m\iota_mK_m$, we have $x\in\iota_{n_j}K_{n_j}$ for
all sufficiently large $j$. By \eqref{eq:conv-level} of
Proposition~\ref{prop:conv-level}, each of
$\norm{(T^{k_j}-A)x}$ and $\norm{((T^*)^{k_j}-A^*)x}$ is then at
most
\[
 \bigl((1+\one{r_j})\tilde\eta_{n_j}+\norm{r_j(T)-A}\bigr)\norm x
 \le 2\norm x/j,
\]
which tends to zero. By \eqref{eq:optimal-limsup} both sequences of
powers are uniformly bounded. Since the union is dense, this proves
$T^{k_j}\to A$ in the strong-$*$ topology.

Taking $A=q(T)$ shows that $\overline{\OO_T(x)}$ contains $q(T)x$ for every
polynomial $q$. These vectors are dense for $x\ne0$ by
Proposition~\ref{prop:universal-cyclicity}. The same proposition
implies that $T$ has no non-trivial closed invariant subspace.
The orthogonal complement of a closed $T^*$-invariant subspace is
$T$-invariant, so every non-zero vector is cyclic for $T^*$ as well.
For every polynomial $p$, taking $q(z)=\overline{p(\bar z)}$ gives
$q(T)^*=p(T^*)$. The adjoint convergence just proved therefore puts
$p(T^*)x$ in $\overline{\OO_{T^*}(x)}$. Thus every non-zero vector
is hypercyclic for both $T$ and $T^*$.

Finally, $\liminf_j\norm{T^{k_j}}\ge\max\{1,\norm A\}$, as explained
after the statement of Theorem~A (here directly: $\norm{T^k}\ge
r(T)^k=1$ since $\sigma(T)=\overline\DD$). Together with
\eqref{eq:optimal-limsup} this gives
$\lim_j\norm{T^{k_j}}=\max\{1,\norm A\}$.
\end{proof}

\medskip
\emph{A remark on the spectrum.} Neither $T$ nor $T^*$ has an
eigenvalue, since an eigenvector would span a non-trivial closed
invariant subspace. Hence, for every $\zeta\in\overline\DD$, the
operator $T-\zeta I$ is injective and has dense range (the orthogonal
complement of its range is the kernel of $T^*-\bar\zeta I$), but it is
not bounded below, by Proposition~\ref{prop:tower-spectrum}. Thus the
whole spectrum of $T$ is continuous spectrum.

\emph{Other possible extensions and variations.}
Both the original construction yielding a counterexample to the invariant
subspace problem and the construction presented here are highly flexible
and can be adapted to obtain a range of additional properties.
We do not pursue these extensions in the present paper.

\section*{AI disclosure}
The authors used several large language models to study the coupled-block construction and to develop its adaptation to the invariant subset problem. The first counterexamples to the invariant subset problem were obtained independently by Lua Viana Reis and Catalin Badea using Claude and ChatGPT. A Lean~4 formalisation of Lua Viana Reis's counterexample, checked by
two independent kernels, is available in~\cite{ReisLean}. 

The present paper gives a complete, self-contained proof written for
the mathematical reader. The construction presented here is a modified version designed to establish further properties of the operator, including an optimal estimate of its norm and an analysis of its adjoint. A Lean~4 formalisation of the results of the present paper is available at \url{https://invariant-subsets.pages.dev/subset/}.  

The authors take full responsibility for all arguments, statements, and conclusions in the paper.

\section*{Acknowledgements}
This work was supported by the CDP C2EMPI and its institutional
partners through the project R-CDP-24-004-C2EMPI, by the EU COST
network OC-2025-1-28418, by the S\~ao Paulo
Research Foundation (FAPESP) through the grant \#2026/02066-9, and by the ERC Synergy grant HALF
101224275.

\begingroup
\small
\raggedright

\endgroup
\end{document}